\documentclass[12pt,reqno]{amsart}
\usepackage[T1]{fontenc}
\usepackage[utf8]{inputenc}
\usepackage{lmodern}
\usepackage{amsmath,amssymb,amsthm}
\usepackage[margin=1.1in]{geometry}
\usepackage{booktabs}
\usepackage{array}
\usepackage{enumitem}
\usepackage{microtype}
\usepackage[hidelinks]{hyperref}
\newtheorem{theorem}{Theorem}[section]
\newtheorem{proposition}[theorem]{Proposition}
\newtheorem{lemma}[theorem]{Lemma}
\newtheorem{corollary}[theorem]{Corollary}
\newtheorem{conjecture}[theorem]{Conjecture}
\theoremstyle{definition}
\newtheorem{definition}[theorem]{Definition}
\newtheorem{remark}[theorem]{Remark}
\newtheorem{question}[theorem]{Question}
\newtheorem{fact}[theorem]{Input}
\newcommand{\Z}{\mathbb Z}
\newcommand{\Q}{\mathbb Q}
\newcommand{\cS}{\mathcal S}
\newcommand{\cF}{\mathcal F}
\newcommand{\lk}{\operatorname{lk}}

\newcommand{\tri}{\Delta}

\title[Finite type invariants]{Finite type invariants of exotic four spheres and string links}
\author{Zhenghan Wang}
\email{zhenghwa@math.ucsb.edu}
\address{Department of Mathematics, University of California, Santa Barbara, CA 93106, USA}
\dedicatory{Dedicated to the memory of Xiao-Song Lin, who invented string links and finite type invariants}

\begin{document}

\begin{abstract}
We see a striking analogy between homology $3$-spheres in dimension three and homotopy $4$-spheres in dimension four. As evidence for this analogy, we propose a theory of finite type invariants of homotopy $4$-spheres that is parallel to Ohtsuki's theory for homology $3$-spheres. Surgery on algebraically split links is replaced by surgery on links of tori, and the condition ``algebraically split'' by the condition that the surgery directions are null-homotopic in the complement. We develop the basic properties of this theory, and explain how it is related to string links and their Vassiliev invariants. We also show, given the construction of OpenAI, that their exotic $4$-spheres are obtained by surgery on a single torus in $S^4$, like the one of Alp\"oge and Claude. This hints that the approaches by skein lasagna modules and by gauge theory might be unified, and we believe that finite type invariants are the common ground. Then we study the sequence of surgeries $\Sigma_b$, $b\in\Z$, on the torus in $S^4$ constructed by Alp\"oge and Claude. Taking their results as given, we show that if one rational finite type invariant distinguishes their exotic sphere $\Sigma_1$ from $S^4$, then all but finitely many of the $\Sigma_b$ are exotic, and infinitely many of them are pairwise not diffeomorphic. We also show that their count of non-abelian monopoles defines an invariant $\delta$ of homotopy $4$-spheres, and conjecture that $\delta^2$ is of finite type on this sequence. The value $\delta^2(\Sigma_b)$ should be given by a polynomial in $b$ for an elementary reason: the surgery coefficient $b$ enters only through the mesh of a lattice, and lattice points in polytopes are counted by polynomials. An independent definition and computation of such an invariant would give an independent confirmation of exotic $4$-spheres, and we leave this to the future.
\end{abstract}
\maketitle
\setcounter{tocdepth}{1}
\tableofcontents

\section{Introduction}\label{sec:intro}

The structure of manifolds in its various flavors is a central theme of geometric topology. In high dimensions, algebra is a powerful tool through the surgery exact sequence and the $s$-cobordism theorem \cite{W}. In dimensions two and three, geometry is the organizing principle, through the uniformization of surfaces and the geometrization of $3$-manifolds. Dimension four, the dimension of our physical universe, is the most intriguing and the most difficult. In the topological category, Freedman's theory follows the high dimensional pattern when the fundamental group is good \cite{FQ}. In the smooth category, analysis has been the dominating force until recently, and it has been a dream of many quantum topologists to detect exotic smooth structures on $4$-manifolds with quantum invariants. A glimpse of success came only recently \cite{RW}. Then things changed dramatically, with the announcements of counterexamples to the smooth four dimensional Poincar\'e conjecture: one by OpenAI \cite{X,E,D}, and one by Alp\"oge and Claude \cite{AC}. This advance, if verified, suggests an enchanting garden of smooth homotopy $4$-spheres. What would be an organizing principle for smooth four manifolds, in particular these new exotic four spheres?

Our guide is a striking analogy between homology $3$-spheres in dimension three and homotopy $4$-spheres in dimension four. In Ohtsuki's theory of finite type invariants of integral homology $3$-spheres \cite{O}, the crossing changes of Vassiliev's theory of knots are replaced by surgeries on algebraically split links. As evidence for the analogy, we propose a parallel theory for homotopy $4$-spheres: links are replaced by links of tori, and the condition ``algebraically split'' by the condition that the surgery directions are null-homotopic in the complement. Tori play a central role in all the new constructions of exotic $4$-spheres, and surgery on tori---an analogue of Dehn surgery on knots---is the move on which our theory is built.

In this paper, we first develop the basic properties of this new finite type invariant theory of homotopy $4$-spheres, and explain how it is related to string links and their Vassiliev invariants in dimension three. We also show, given the construction of \cite{X}, that the exotic $4$-spheres of \cite{X} are obtained by surgery on a single torus in $S^4$, like the one of \cite{AC}. The first ones are detected by skein lasagna modules, and the second one by gauge theory. So it is natural to look for a unification of the two approaches. In dimension three, the quantum invariants of homology $3$-spheres expand into finite type invariants. We believe that the same is true in dimension four, that is, that the invariants from both approaches can be expanded into finite type invariants of homotopy $4$-spheres. Then we study, as an example, the sequence of surgeries $\Sigma_b$, $b\in\Z$, on the torus in $S^4$ constructed by Alp\"oge and Claude. Taking their results as given, we show that if one rational finite type invariant distinguishes their exotic sphere $\Sigma_1$ from $S^4$, then all but finitely many of the $\Sigma_b$ are exotic, and infinitely many of them are pairwise not diffeomorphic. We also show that their count of non-abelian monopoles defines an invariant $\delta$ of homotopy $4$-spheres, and conjecture that $\delta^2$ is of this kind on the sequence. The value $\delta^2(\Sigma_b)$ should be given by a polynomial in $b$ for an elementary reason: the surgery coefficient $b$ enters only through the mesh of a lattice, and lattice points in polytopes are counted by polynomials. An independent definition and computation of such an invariant, for example by topological means, would give an independent confirmation of exotic $4$-spheres, and we leave this to the future.

We now describe the theory and the results in more detail. To see how the two finite type invariant theories in dimensions three and four compare, recall that in dimension three one does surgery on the components of a link $L$ in a homology sphere $M$, and forms an alternating sum over all sublinks. An invariant is of finite type if it vanishes on these sums for all links with sufficiently many components. The link has to be algebraically split, so that every surgery gives a homology sphere again. In dimension four, we do surgery on the components of a link of tori in a homotopy sphere $\Sigma$. Each torus comes with a direction---a curve on it. To stay among homotopy spheres, we have to control the fundamental group and not only homology. So we require that the directions are \emph{null-homotopic} in the complement of the link. This is our analogue of ``algebraically split''. Table~\ref{tab:dict} in Section~\ref{sec:three} is a dictionary between the two worlds.

Section~\ref{sec:part1} contains our theory of finite type invariants of homotopy $4$-spheres. It stays within standard topology and does not depend on any recent work, except for Sections~\ref{sec:strings} and~\ref{sec:trivial}, where we find a close connection between exotic $4$-spheres and string links and their finite type invariants.

The main findings in this section are the following.
\begin{itemize}
\item We define finite type invariants of homotopy $4$-spheres, and show that the theory never leaves the class of homotopy $4$-spheres (Section~\ref{sec:theory}).
\item Along the sequence of surgeries on one torus, for example the one in $S^4$ constructed by Alp\"oge and Claude, a finite type invariant with rational values is a polynomial in the surgery coefficient. With values in $\mathbb F_\ell$, it is a periodic function whose period is a power of $\ell$ (Proposition~\ref{prop:lines}, Lemma~\ref{lem:period}).
\item Given the construction of \cite{X}, every finite type invariant pulls back to a Vassiliev invariant of pairs of $2$-string links, of a restricted form (Theorem~\ref{thm:product}).
\item Given the construction of \cite{X}, each exotic $4$-sphere of \cite{X} is obtained by one surgery on a torus in $S^4$ that is topologically unknotted and smoothly knotted (Theorem~\ref{thm:onetorus}).
\end{itemize}

Section~\ref{sec:part2} is devoted to one example. In \cite{AC} a torus $F\subset S^4$ is constructed such that one surgery on $F$ is an exotic $4$-sphere. We consider all surgeries $\Sigma_b$, $b\in\Z$, in the same direction. So $\Sigma_0=S^4$, and $\Sigma_1$ is the exotic sphere of \cite{AC}. By our theory a rational invariant of finite type of degree $\le d$ is a polynomial in $b$ of degree $\le d$ on this sequence. So if it distinguishes $\Sigma_1$ from $S^4$, then $\Sigma_b$ is exotic for all $b$ with at most $d$ exceptions, and infinitely many of the $\Sigma_b$ are pairwise not diffeomorphic (Theorem~\ref{thm:main}).

The count of non-abelian monopoles in \cite{AC} is a candidate for such an invariant. We show, given \cite{AC}, that it defines an invariant $\delta$ of oriented homotopy $4$-spheres, wherever it is defined (Theorem~\ref{thm:unique}). It takes even values, $\delta(S^4)=0$, and $\delta(\Sigma_1)$ is twice an odd number. We conjecture that $\delta(\Sigma_b)=2|m(b)|$ for all $b\in\Z$ with a polynomial $m(t)$ of degree at most $4$. Then $\delta^2$ is of finite type of degree at most $8$ on the sequence $\{\Sigma_b\}$, and not constant. We believe that $m(b)=b^2(2b-1)^2$, so that all $\Sigma_b$ with $b\ne0$ would be exotic. We explain the picture behind the conjecture, in which $m(b)$ counts lattice points in a polytope. Section~\ref{sec:part2} also contains a heuristic analogy with Milnor's $\bar\mu$-invariants.

We list what each result rests on in Section~\ref{sec:rests}. Section~\ref{sec:part2} is not an independent proof that exotic $4$-spheres exist. We also do not know an invariant that is of finite type for \emph{all} links of tori and not constant.

Given the status of the subject, we want to be clear about what our results depend on. A statement that begins with ``Given'', or is marked ``given \cite{AC}'', uses results of recent manuscripts, which we take as given. The main ones are listed as Inputs to our results.

\section{Finite type invariants of homotopy 4-spheres}\label{sec:part1}

Quantum invariants can be loosely defined as those that arise as partition functions of topological quantum field theories (TQFTs). An early hint that they might see smooth structures on $4$-manifolds is the proof of Rochlin's theorem from the Crane--Yetter TQFTs \cite{Rob}. Rochlin's theorem leads to a $\Z/2$-valued invariant of integral homology $3$-spheres, and one important development is its lift to an integer valued invariant, the Casson invariant. Ohtsuki's theory of finite type invariants of integral homology $3$-spheres places the Casson invariant as the first nontrivial invariant in a whole hierarchy. Our theory suggests a lift of this picture to homotopy $4$-spheres in dimension four. We believe that the complexity of both integral homology $3$-spheres and homotopy $4$-spheres comes from knots. Therefore, we seek a theory of finite type invariants of homotopy $4$-spheres that is fully parallel to the one in dimension three.

From the point of view of physics, finite type invariants come from perturbative expansions of the quantum invariants of TQFTs. For homology $3$-spheres, the expansion is around the trivial flat connection \cite{Roz}. Hence it would not be surprising if finite type invariants capture things that derived TQFTs can. The derived skein lasagna module is an important ingredient in the detection of exoticness of homotopy $4$-spheres in \cite{X}.

\subsection{Homology 3-spheres: Ohtsuki's theory}\label{sec:three}

We recall Ohtsuki's theory first. One survey of finite type invariants in dimension three is \cite{Li}.

Let $M$ be an oriented integral homology $3$-sphere. A link $L\subset M$ is \emph{algebraically split} if all its pairwise linking numbers are zero. If every component has framing $\pm1$, surgery on any sublink $L'\subseteq L$ gives a homology $3$-sphere $M_{L'}$ again, because the linking matrix is diagonal with entries $\pm1$. Put
\[
[M;L]=\sum_{L'\subseteq L}(-1)^{|L'|}M_{L'} ,
\]
an element of the free abelian group on the set of homology $3$-spheres. An invariant is of \emph{finite type of degree $\le d$} if its linear extension vanishes on $[M;L]$ for all such links with $d+1$ components. 

The following facts confirm that this is a good definition.
\begin{enumerate}[label=(\arabic*)]
\item For each $d$ the space of rational invariants of degree $\le d$ is finite dimensional \cite{O}.
\item The degree of a rational invariant is a multiple of $3$ (Garoufalidis and Levine, see \cite[Sec.~2]{Li}).
\item The Casson invariant has degree $3$, and in degree $\le5$ there is nothing else besides constants \cite[Sec.~4]{Li}. Ohtsuki's invariant $\lambda_n$, extracted from the $SU(2)$ quantum invariants, has degree $\le3n$ \cite{KS}.
\item If $\lambda$ is of finite type, then $K\mapsto\lambda(S^3_K)$, where $S^3_K$ is the surgery on a knot $K$ with framing $1$, is a Vassiliev invariant of knots \cite[Sec.~6]{Li}. For the Casson invariant it is the coefficient $a_2$ of the Conway polynomial.
\end{enumerate}
The theory is also useful for explicit questions. In \cite{LW1,LW2} surgery formulas and finite type arguments were used to show that $\lambda_2$ is always divisible by $3$, and that $\lambda_1\equiv2\lambda_2$ modulo $24$.

We follow a similar approach in dimension four with the dictionary in Table~\ref{tab:dict}. The last three lines show the current status of our theory.

\begin{table}[ht]
\centering\small
\renewcommand{\arraystretch}{1.25}
\begin{tabular}{@{}p{0.45\textwidth}p{0.48\textwidth}@{}}
\toprule
Homology $3$-spheres & Homotopy $4$-spheres\\ \midrule
knot with a framing & torus with a direction\\
algebraically split link & $\pi_1$-null link of tori\\
linking numbers $0$, so $H_1$ stays $0$ & directions null-homotopic, so $\pi_1$ stays $1$\\
surgery with framing $\pm1$ & torus surgery with multiplicity $\pm1$\\
$1/q$ surgery on $K$ & torus surgery with multiplicity $q$\\
$|q|$ parallel copies of $K$ & $|q|$ parallel copies of the torus\\
crossing change of a knot & surgery on $S^1\times$ (crossing circle)\\
Vassiliev invariants of knots & Vassiliev invariants of pairs of $2$-string links (given \cite{X})\\ \midrule
Casson invariant, degree $3$ & $\delta^2$ on one sequence, degree $\le8$ (conjectural)\\
finite dimensional in each degree & not known\\
degree $0$ means constant & not known\\
\bottomrule
\end{tabular}
\medskip
\caption{A dictionary between dimensions three and four.}\label{tab:dict}
\end{table}

\vspace{0pt plus 7\baselineskip}\penalty-400\vspace{0pt plus -7\baselineskip}
\subsection{Homotopy 4-spheres: the theory of links of tori}\label{sec:theory}

\subsubsection{Surgery on tori}
Let $\cS$ be the set of oriented smooth homotopy $4$-spheres up to orientation preserving diffeomorphism. Let $\Sigma\in\cS$ and let
\[
T=T_1\sqcup\dots\sqcup T_n\subset\Sigma
\]
be disjoint embedded oriented tori. We call $T$ a \emph{link of tori}. Since $H_2(\Sigma)=0$, each $T_i$ has a trivial normal bundle. There is a canonical framing, for which the push-offs of curves on $T_i$ are null-homologous in $\Sigma\setminus T_i$. Let $\mu_i$ be the meridian of $T_i$ and $W=\Sigma\setminus\nu T$ the exterior.

A \emph{direction} on $T_i$ is a primitive class $\alpha_i\in H_1(T_i;\Z)$, that is, a simple closed curve on $T_i$ up to isotopy. We write $\alpha_i'$ for its push-off to $\partial\nu T_i$. \emph{Surgery on $T_i$ of multiplicity $q\in\Z$} removes $\nu T_i\cong T^2\times D^2$ and glues it back so that the curve $\mu_i+q\,\alpha_i'$ bounds the disk. Multiplicity $0$ changes nothing.

\subsubsection{The definition}
\begin{definition}\label{def:null}
The pair $(T,\alpha)$ is \emph{$\pi_1$-null} if every $\alpha_i'$ is null-homotopic in the exterior $W$.
\end{definition}

For $I\subseteq\{1,\dots,n\}$ and $q\in\Z^n$, let $\Sigma_{I,q}$ be the result of the surgeries of multiplicity $q_i$ on $T_i$ for $i\in I$. We write $\Sigma_I$ if all $q_i=1$, and $\Sigma_q$ if $I=\{1,\dots,n\}$.

\begin{definition}\label{def:ft}
For a $\pi_1$-null link $(T,\alpha)$ put
\[
[\Sigma;T,\alpha]=\sum_{I}(-1)^{|I|}\,\Sigma_I\ \in\Z[\cS].
\]
Let $R$ be a commutative ring, and let $\cF_n\subseteq R[\cS]$ be spanned by these elements for all $\pi_1$-null links with $n$ components. An invariant $v:\cS\to R$ is \emph{of finite type of degree $\le d$} if its linear extension vanishes on $\cF_{d+1}$.
\end{definition}

The definition makes sense because of the following lemma, which also explains the $\pi_1$-null condition.

\begin{lemma}\label{lem:stay}
If $(T,\alpha)$ is $\pi_1$-null, all $\Sigma_{I,q}$ are homotopy $4$-spheres.
\end{lemma}
\begin{proof}
The group $\pi_1(\Sigma_{I,q})$ is $\pi_1(W)$ modulo the elements $\mu_i(\alpha_i')^{q_i}$ for $i\in I$ and $\mu_j$ for $j\notin I$. Since $\alpha_i'=1$ in $\pi_1(W)$, these are the same relations as for $\Sigma$ itself, and the quotient is $\pi_1(\Sigma)=1$. Torus surgery preserves the Euler characteristic, so it is $2$. A closed simply connected $4$-manifold with Euler characteristic $2$ is a homotopy sphere.
\end{proof}

\subsubsection{Basic properties}
\begin{lemma}\label{lem:closure}
Let $(T,\alpha)$ be $\pi_1$-null.
\begin{enumerate}[label=(\alph*)]
\item Sublinks are $\pi_1$-null. After surgery on some components, the new core tori and the remaining tori form a $\pi_1$-null link, with the same directions.
\item If a parallel copy of a component is added, with the same direction, the link stays $\pi_1$-null.
\end{enumerate}
\end{lemma}
\begin{proof}
(a) Filling in a component only adds relations. After a surgery the exterior $W$ and the curves $\alpha_i'$ are the same as before. (b) The new exterior is $W\cup P$, where $P=T^2\times(\text{disk with two holes})$ is glued to $W$ along a $T^3$. The push-off for the new copy is freely homotopic in $P$ to $\alpha_i'$, which is trivial in $\pi_1(W)$.
\end{proof}

Surgeries of multiplicities $q_1,\dots,q_k$ on $k$ parallel copies of one torus have the same effect as one surgery of multiplicity $q_1+\dots+q_k$. This is the analogue of the fact that $1/q$ surgery on a knot is surgery on $|q|$ parallel copies. We use it all the time.

\begin{lemma}\label{lem:mult}
Let $(T,\alpha)$ be $\pi_1$-null with $n$ components, and $q\in\Z^n$. Then $\sum_I(-1)^{|I|}\Sigma_{I,q}\in\cF_n$. So we get the same theory if we allow multiplicities $\pm1$, or all multiplicities.
\end{lemma}
\begin{proof}
Let $\tau_i$ be the shift of the $i$-th multiplicity by one. The sum is $\prod_i(1-\tau_i^{q_i})$ applied to the function $q'\mapsto\Sigma_{q'}$, at $q'=0$. Each $1-\tau_i^{q_i}$ is a multiple of $1-\tau_i$ in $\Z[\tau_i^{\pm1}]$. So the sum is a combination of terms $\prod_i(1-\tau_i)$ applied at various $q'$, and such a term is $[\Sigma_{q'};T',\alpha]$, where $T'$ is the link of the new cores. By Lemma~\ref{lem:closure}(a) it is $\pi_1$-null.
\end{proof}

\begin{lemma}\label{lem:filt}
The spaces $\cF_n$ have the following properties.
\begin{enumerate}[label=(\alph*)]
\item $R[\cS]=\cF_0\supseteq\cF_1\supseteq\cF_2\supseteq\cdots$, and $\cF_m\cdot\cF_n\subseteq\cF_{m+n}$ for the product given by connected sum.
\item If $v$ and $w$ are of finite type of degrees $\le d$ and $\le e$, then $vw$ is of finite type of degree $\le d+e$.
\end{enumerate}
\end{lemma}
\begin{proof}
(a) Let $T$ have $n+1$ components, and let $T^-$ be $T$ without the last one. Then
\[
[\Sigma;T]=[\Sigma;T^-]-[\Sigma_{\{n+1\}};T^-],
\]
and both links on the right are $\pi_1$-null by Lemma~\ref{lem:closure}(a). For the product, $[\Sigma;T]\cdot[\Sigma';T']=[\Sigma\#\Sigma';T\sqcup T']$, and the link on the right is $\pi_1$-null since the fundamental group of its exterior is the free product of the two groups. (b) This is the Leibniz rule for differences: an alternating sum of $vw$ over $d+e+1$ components is a sum of products of an alternating sum of $v$ over a set $A$ of components and one of $w$ over the complement of $A$. Either $|A|\ge d+1$ or the complement has at least $e+1$ elements.
\end{proof}

\subsubsection{Sequences of surgeries}\label{sec:lines}
A single torus gives a whole sequence of homotopy $4$-spheres, indexed by the integers. This is where invariants can be computed.

\begin{proposition}\label{prop:lines}
Let $(T,\alpha)$ be $\pi_1$-null with $n$ components, and let $v$ be of finite type of degree $\le d$. Then the function $\Z^n\to R$, $q\mapsto v(\Sigma_q)$, is killed by all differences of order $d+1$. If $R=\Q$, it is a polynomial of degree $\le d$.
\end{proposition}
\begin{proof}
A difference of order $d+1$ of this function at $q$ is, up to sign, the value of $v$ on $[\Sigma_q;T']$ for a link $T'$ of $d+1$ parallel copies of components. By Lemma~\ref{lem:closure} this link is $\pi_1$-null.
\end{proof}

For one torus we call $\{\Sigma_q\}_{q\in\Z}$ the \emph{sequence} of $(T,\alpha)$. If an invariant $f$ is defined on the spheres of a sequence, we say that $f$ is \emph{of finite type of degree $\le d$ on the sequence} if $q\mapsto f(\Sigma_q)$ is killed by all differences of order $d+1$. By the proof above, this is the condition of Definition~\ref{def:ft} for the links that consist of parallel copies of the given torus. So it is necessary for finite type, and it is the condition that we use in Section~\ref{sec:part2}.

\subsubsection{Finite fields}
Over $\mathbb F_\ell$, $\ell$ a prime, the condition has another form.

\begin{lemma}\label{lem:period}
A function $f:\Z^n\to\mathbb F_\ell$ is killed by all differences of some order if and only if it is periodic in each variable with a power of $\ell$ as period. For $n=1$, $f$ has period $\ell^k$ if and only if it is killed by the differences of order $\ell^k$.
\end{lemma}
\begin{proof}
Let $\tau_i$ be the shift in the $i$-th variable. Over $\mathbb F_\ell$ we have $(\tau_i-1)^{\ell^k}=\tau_i^{\ell^k}-1$. So if $f$ is killed by all differences of order $\ell^k$, it has period $\ell^k$ in each variable. Conversely, let $f$ have period $\ell^k$ in each variable. A difference of order $n(\ell^k-1)+1$ contains some factor $(\tau_i-1)^{\ell^k}$ and kills $f$.
\end{proof}

So finite type over $\mathbb F_\ell$ is a condition of $\ell$-adic continuity. There are more such invariants than reductions of rational ones. On the other hand, a nonconstant function of $q$ modulo $2$ is of finite type over $\mathbb F_2$, but not over $\mathbb F_3$.

\subsubsection{Degree zero}
In dimension three, invariants of degree $0$ are constant, since every homology $3$-sphere can be reached from $S^3$ by surgeries on algebraically split links. In dimension four, an invariant of degree $0$ takes the same value on $\Sigma$ and $\Sigma'$ if they are related by a sequence of surgeries on $\pi_1$-null tori. We do not know whether every homotopy $4$-sphere can be reached from $S^4$ in this way (Question~\ref{q:zero}). For the spheres $\Sigma_b$ of Section~\ref{sec:part2} this is true by construction.

\subsection{String links and homotopy 4-spheres}\label{sec:strings}

In dimension three, knots give homology spheres by surgery, and finite type invariants of homology spheres give Vassiliev invariants of knots. In dimension four, the construction of \cite{X} gives homotopy $4$-spheres from \emph{pairs of $2$-string links}. We first describe the construction, in more general form than in \cite{X}, where only knots are used. Then we show that finite type invariants again pull back to Vassiliev invariants. This section uses the manuscript \cite{X}, through two Inputs, and the construction in \cite{E}. It is not used in Section~\ref{sec:part2}.

\subsubsection{The construction of homotopy $4$-spheres in \cite{X}, with string links}\label{sec:openai}
The construction is given in \cite[Sec.~2]{X} for pairs of knots. We describe it here in our own framework, because it is not yet widely known, and because \emph{string links do not appear in \cite{X}}. There a knot enters through two parallel strands. We observe that nothing changes if the two parallel strands are replaced by an arbitrary $2$-string link, and this is what makes the connection with Vassiliev invariants natural.

The construction in \cite[Sec.~2]{X} starts with a compact $4$-manifold $O$, whose boundary consists of eight pieces that are fibred by circles. Four \emph{bars} are attached, and each bar joins two of the eight pieces. Then the boundary consists of four $3$-tori, and these are filled with four \emph{caps} $T^2\times D^2$:
\[
X\;=\;O\;\cup\;\text{(four bars)}\;\cup\;\text{(four caps)} .
\]
The string links are put into two of the bars. Everything else is fixed.

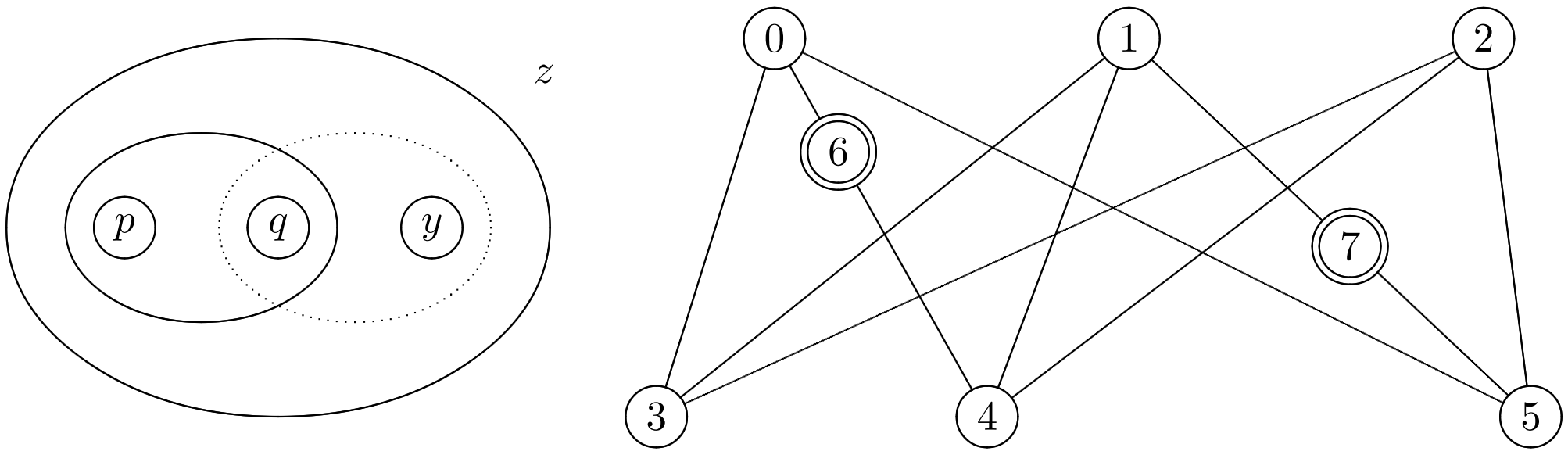
\begin{figure}[ht]
\centering
\setlength{\unitlength}{1mm}
\begin{picture}(134,46)(0,-3)
\qbezier(47.00,20.00)(47.00,26.63)(40.26,31.31)
\qbezier(40.26,31.31)(33.53,36.00)(24.00,36.00)
\qbezier(24.00,36.00)(14.47,36.00)(7.74,31.31)
\qbezier(7.74,31.31)(1.00,26.63)(1.00,20.00)
\qbezier(1.00,20.00)(1.00,13.37)(7.74,8.69)
\qbezier(7.74,8.69)(14.47,4.00)(24.00,4.00)
\qbezier(24.00,4.00)(33.53,4.00)(40.26,8.69)
\qbezier(40.26,8.69)(47.00,13.37)(47.00,20.00)
\qbezier(13.60,20.00)(13.60,21.08)(12.84,21.84)
\qbezier(12.84,21.84)(12.08,22.60)(11.00,22.60)
\qbezier(11.00,22.60)(9.92,22.60)(9.16,21.84)
\qbezier(9.16,21.84)(8.40,21.08)(8.40,20.00)
\qbezier(8.40,20.00)(8.40,18.92)(9.16,18.16)
\qbezier(9.16,18.16)(9.92,17.40)(11.00,17.40)
\qbezier(11.00,17.40)(12.08,17.40)(12.84,18.16)
\qbezier(12.84,18.16)(13.60,18.92)(13.60,20.00)
\put(11.00,20.00){\makebox(0,0){\footnotesize $p$}}
\qbezier(26.60,20.00)(26.60,21.08)(25.84,21.84)
\qbezier(25.84,21.84)(25.08,22.60)(24.00,22.60)
\qbezier(24.00,22.60)(22.92,22.60)(22.16,21.84)
\qbezier(22.16,21.84)(21.40,21.08)(21.40,20.00)
\qbezier(21.40,20.00)(21.40,18.92)(22.16,18.16)
\qbezier(22.16,18.16)(22.92,17.40)(24.00,17.40)
\qbezier(24.00,17.40)(25.08,17.40)(25.84,18.16)
\qbezier(25.84,18.16)(26.60,18.92)(26.60,20.00)
\put(24.00,20.00){\makebox(0,0){\footnotesize $q$}}
\qbezier(39.60,20.00)(39.60,21.08)(38.84,21.84)
\qbezier(38.84,21.84)(38.08,22.60)(37.00,22.60)
\qbezier(37.00,22.60)(35.92,22.60)(35.16,21.84)
\qbezier(35.16,21.84)(34.40,21.08)(34.40,20.00)
\qbezier(34.40,20.00)(34.40,18.92)(35.16,18.16)
\qbezier(35.16,18.16)(35.92,17.40)(37.00,17.40)
\qbezier(37.00,17.40)(38.08,17.40)(38.84,18.16)
\qbezier(38.84,18.16)(39.60,18.92)(39.60,20.00)
\put(37.00,20.00){\makebox(0,0){\footnotesize $y$}}
\qbezier(29.00,20.00)(29.00,23.31)(25.63,25.66)
\qbezier(25.63,25.66)(22.26,28.00)(17.50,28.00)
\qbezier(17.50,28.00)(12.74,28.00)(9.37,25.66)
\qbezier(9.37,25.66)(6.00,23.31)(6.00,20.00)
\qbezier(6.00,20.00)(6.00,16.69)(9.37,14.34)
\qbezier(9.37,14.34)(12.74,12.00)(17.50,12.00)
\qbezier(17.50,12.00)(22.26,12.00)(25.63,14.34)
\qbezier(25.63,14.34)(29.00,16.69)(29.00,20.00)
\qbezier[12](42.00,20.00)(42.00,23.31)(38.63,25.66)
\qbezier[12](38.63,25.66)(35.26,28.00)(30.50,28.00)
\qbezier[12](30.50,28.00)(25.74,28.00)(22.37,25.66)
\qbezier[12](22.37,25.66)(19.00,23.31)(19.00,20.00)
\qbezier[12](19.00,20.00)(19.00,16.69)(22.37,14.34)
\qbezier[12](22.37,14.34)(25.74,12.00)(30.50,12.00)
\qbezier[12](30.50,12.00)(35.26,12.00)(38.63,14.34)
\qbezier[12](38.63,14.34)(42.00,16.69)(42.00,20.00)
\put(46.50,33.00){\makebox(0,0){\footnotesize $z$}}
\qbezier(65.22,33.52)(61.00,20.00)(56.78,6.48)
\qbezier(67.27,33.73)(68.55,31.46)(69.83,29.19)
\qbezier(68.33,34.84)(98.00,20.00)(127.67,5.16)
\qbezier(128.11,5.78)(122.57,10.99)(117.03,16.21)
\qbezier(93.97,34.38)(76.00,20.00)(58.03,5.62)
\qbezier(123.64,34.92)(91.00,20.00)(58.36,5.08)
\qbezier(95.09,33.57)(90.00,20.00)(84.91,6.43)
\qbezier(97.89,34.22)(105.13,27.41)(112.37,20.59)
\qbezier(82.73,6.27)(77.85,14.94)(72.97,23.61)
\qbezier(123.93,34.42)(105.00,20.00)(86.07,5.58)
\qbezier(126.32,33.42)(128.00,20.00)(129.68,6.58)
\qbezier(68.60,36.00)(68.60,37.08)(67.84,37.84)
\qbezier(67.84,37.84)(67.08,38.60)(66.00,38.60)
\qbezier(66.00,38.60)(64.92,38.60)(64.16,37.84)
\qbezier(64.16,37.84)(63.40,37.08)(63.40,36.00)
\qbezier(63.40,36.00)(63.40,34.92)(64.16,34.16)
\qbezier(64.16,34.16)(64.92,33.40)(66.00,33.40)
\qbezier(66.00,33.40)(67.08,33.40)(67.84,34.16)
\qbezier(67.84,34.16)(68.60,34.92)(68.60,36.00)
\put(66.00,36.00){\makebox(0,0){\footnotesize $0$}}
\qbezier(98.60,36.00)(98.60,37.08)(97.84,37.84)
\qbezier(97.84,37.84)(97.08,38.60)(96.00,38.60)
\qbezier(96.00,38.60)(94.92,38.60)(94.16,37.84)
\qbezier(94.16,37.84)(93.40,37.08)(93.40,36.00)
\qbezier(93.40,36.00)(93.40,34.92)(94.16,34.16)
\qbezier(94.16,34.16)(94.92,33.40)(96.00,33.40)
\qbezier(96.00,33.40)(97.08,33.40)(97.84,34.16)
\qbezier(97.84,34.16)(98.60,34.92)(98.60,36.00)
\put(96.00,36.00){\makebox(0,0){\footnotesize $1$}}
\qbezier(128.60,36.00)(128.60,37.08)(127.84,37.84)
\qbezier(127.84,37.84)(127.08,38.60)(126.00,38.60)
\qbezier(126.00,38.60)(124.92,38.60)(124.16,37.84)
\qbezier(124.16,37.84)(123.40,37.08)(123.40,36.00)
\qbezier(123.40,36.00)(123.40,34.92)(124.16,34.16)
\qbezier(124.16,34.16)(124.92,33.40)(126.00,33.40)
\qbezier(126.00,33.40)(127.08,33.40)(127.84,34.16)
\qbezier(127.84,34.16)(128.60,34.92)(128.60,36.00)
\put(126.00,36.00){\makebox(0,0){\footnotesize $2$}}
\qbezier(58.60,4.00)(58.60,5.08)(57.84,5.84)
\qbezier(57.84,5.84)(57.08,6.60)(56.00,6.60)
\qbezier(56.00,6.60)(54.92,6.60)(54.16,5.84)
\qbezier(54.16,5.84)(53.40,5.08)(53.40,4.00)
\qbezier(53.40,4.00)(53.40,2.92)(54.16,2.16)
\qbezier(54.16,2.16)(54.92,1.40)(56.00,1.40)
\qbezier(56.00,1.40)(57.08,1.40)(57.84,2.16)
\qbezier(57.84,2.16)(58.60,2.92)(58.60,4.00)
\put(56.00,4.00){\makebox(0,0){\footnotesize $3$}}
\qbezier(86.60,4.00)(86.60,5.08)(85.84,5.84)
\qbezier(85.84,5.84)(85.08,6.60)(84.00,6.60)
\qbezier(84.00,6.60)(82.92,6.60)(82.16,5.84)
\qbezier(82.16,5.84)(81.40,5.08)(81.40,4.00)
\qbezier(81.40,4.00)(81.40,2.92)(82.16,2.16)
\qbezier(82.16,2.16)(82.92,1.40)(84.00,1.40)
\qbezier(84.00,1.40)(85.08,1.40)(85.84,2.16)
\qbezier(85.84,2.16)(86.60,2.92)(86.60,4.00)
\put(84.00,4.00){\makebox(0,0){\footnotesize $4$}}
\qbezier(132.60,4.00)(132.60,5.08)(131.84,5.84)
\qbezier(131.84,5.84)(131.08,6.60)(130.00,6.60)
\qbezier(130.00,6.60)(128.92,6.60)(128.16,5.84)
\qbezier(128.16,5.84)(127.40,5.08)(127.40,4.00)
\qbezier(127.40,4.00)(127.40,2.92)(128.16,2.16)
\qbezier(128.16,2.16)(128.92,1.40)(130.00,1.40)
\qbezier(130.00,1.40)(131.08,1.40)(131.84,2.16)
\qbezier(131.84,2.16)(132.60,2.92)(132.60,4.00)
\put(130.00,4.00){\makebox(0,0){\footnotesize $5$}}
\qbezier(74.00,26.40)(74.00,27.48)(73.24,28.24)
\qbezier(73.24,28.24)(72.48,29.00)(71.40,29.00)
\qbezier(71.40,29.00)(70.32,29.00)(69.56,28.24)
\qbezier(69.56,28.24)(68.80,27.48)(68.80,26.40)
\qbezier(68.80,26.40)(68.80,25.32)(69.56,24.56)
\qbezier(69.56,24.56)(70.32,23.80)(71.40,23.80)
\qbezier(71.40,23.80)(72.48,23.80)(73.24,24.56)
\qbezier(73.24,24.56)(74.00,25.32)(74.00,26.40)
\put(71.40,26.40){\makebox(0,0){\footnotesize $6$}}
\qbezier(74.60,26.40)(74.60,27.73)(73.66,28.66)
\qbezier(73.66,28.66)(72.73,29.60)(71.40,29.60)
\qbezier(71.40,29.60)(70.07,29.60)(69.14,28.66)
\qbezier(69.14,28.66)(68.20,27.73)(68.20,26.40)
\qbezier(68.20,26.40)(68.20,25.07)(69.14,24.14)
\qbezier(69.14,24.14)(70.07,23.20)(71.40,23.20)
\qbezier(71.40,23.20)(72.73,23.20)(73.66,24.14)
\qbezier(73.66,24.14)(74.60,25.07)(74.60,26.40)
\qbezier(117.30,18.40)(117.30,19.48)(116.54,20.24)
\qbezier(116.54,20.24)(115.78,21.00)(114.70,21.00)
\qbezier(114.70,21.00)(113.62,21.00)(112.86,20.24)
\qbezier(112.86,20.24)(112.10,19.48)(112.10,18.40)
\qbezier(112.10,18.40)(112.10,17.32)(112.86,16.56)
\qbezier(112.86,16.56)(113.62,15.80)(114.70,15.80)
\qbezier(114.70,15.80)(115.78,15.80)(116.54,16.56)
\qbezier(116.54,16.56)(117.30,17.32)(117.30,18.40)
\put(114.70,18.40){\makebox(0,0){\footnotesize $7$}}
\qbezier(117.90,18.40)(117.90,19.73)(116.96,20.66)
\qbezier(116.96,20.66)(116.03,21.60)(114.70,21.60)
\qbezier(114.70,21.60)(113.37,21.60)(112.44,20.66)
\qbezier(112.44,20.66)(111.50,19.73)(111.50,18.40)
\qbezier(111.50,18.40)(111.50,17.07)(112.44,16.14)
\qbezier(112.44,16.14)(113.37,15.20)(114.70,15.20)
\qbezier(114.70,15.20)(116.03,15.20)(116.96,16.14)
\qbezier(116.96,16.14)(117.90,17.07)(117.90,18.40)
\end{picture}
\caption{Left: the fibre $F$. The disk bounded by the solid curve makes a half turn over $B$, and the disk bounded by the dotted curve makes a full turn over $C$. Right: the eight seams of $\partial O$. Each edge is a torus along which two seams meet, and crossings of edges have no meaning. The double circles are the seams with an exceptional fibre. Each of $0,1,2$ is connected with each of $3,4,5$, once through $6$ and once through $7$. The bars join $0$ with $3$, $1$ with $2$, $4$ with $5$, and $6$ with $7$.}\label{fig:O}
\end{figure}

\smallskip
\emph{Step 1: the fixed piece $O$.} Let $F$ be a sphere with four holes, drawn as a disk with three inner holes $p,q,y$ and the outer hole $z$ (Figure~\ref{fig:O}, left). Take the bundle with fibre $F$ over a pair of pants, whose monodromy around the first boundary circle $B$ of the base is the half twist that exchanges $p$ and $q$, and around the second one $C$ is the full twist of $q$ and $y$. Around the third boundary circle $A$ it is then a half twist too, up to conjugation and twists along the boundary. Its Euler characteristic is $(-2)(-1)=2$.

The boundary of this bundle has two kinds of pieces, called \emph{seams}.
\begin{itemize}
\item The boundary circles of the fibre, over the whole base. Since $p$ and $q$ are exchanged, there are three of them: seam $0$ for $\{p,q\}$, seam $1$ for $y$, and seam $2$ for $z$.
\item The fibre $F$, over the boundary circles of the base. Over $A$ this is seam $3$. Over $B$ a disk that contains $p$ and $q$ rotates, and the rest of the fibre does not move. We cut along the boundary of the disk, and call the part at rest seam $4$ and the rotating part seam $6$. In the same way we get seams $5$ and $7$ over $C$.
\end{itemize}
Each seam is a union of circles. We write $x_i$ for the circle fibre of seam $i$. Finally one attaches $(S^1\times D^2)\times I$ along the torus where seams $0$ and $7$ meet, such that the curve $x_7+2x_0$ bounds the disk $D^2$. The result is $O$. Now the seams $0,\dots,5$ are circles times pairs of pants. The seams $6$ and $7$ are circles over an annulus, with one exceptional fibre of order two. The seams meet along the eleven tori in Figure~\ref{fig:O}, right.

\smallskip
\emph{Step 2: the bars.} The bars are attached to the pairs of seams $03$, $12$, $45$ and $67$. The bar $67$ is seam $6$ times an interval. The other three have the form
\[
S^1\times H,\qquad H\text{ a compact oriented $3$-manifold whose boundary has genus two,}
\]
together with a \emph{marking} of $\partial H$: a separating curve $e$, the \emph{external circle}, that divides $\partial H$ into two punctured tori, and a nonseparating curve in each of them, the \emph{self circles} $a_1$ and $a_2$. If we remove neighbourhoods of the three curves from $\partial H$, two pairs of pants remain. Circle times these is glued to the two seams, circle fibre to circle fibre. What remains free of $\partial(S^1\times H)$ are three strips $S^1\times(\text{annulus})$. Two of them lead from a seam back to itself, and one leads from one seam to the other. The identifications along the strips are given in Table~\ref{tab:bars}, and they do not depend on $H$. The simplest choice is $H=\Sigma_{1,1}\times I$, a punctured torus times an interval, with $a_1$ and $a_2$ two curves on the two ends that meet once in the projection to $\Sigma_{1,1}$. This is the choice for the bar $45$.

\begin{figure}[ht]
\centering
\setlength{\unitlength}{1mm}
\begin{picture}(110,44)(-6,-4)
\put(0,0){\framebox(34,36){}}
\put(8,13){\framebox(18,11){$\sigma$}}
\put(12,0){\line(0,1){13}}
\put(12,24){\line(0,1){12}}
\put(12,0){\circle*{1}}
\put(12,36){\circle*{1}}
\put(23,0){\line(0,1){13}}
\put(23,24){\line(0,1){12}}
\put(23,0){\circle*{1}}
\put(23,36){\circle*{1}}
\qbezier(14.60,5.00)(14.60,5.41)(13.84,5.71)
\qbezier(13.84,5.71)(13.08,6.00)(12.00,6.00)
\qbezier(12.00,6.00)(10.92,6.00)(10.16,5.71)
\qbezier(10.16,5.71)(9.40,5.41)(9.40,5.00)
\qbezier(9.40,5.00)(9.40,4.59)(10.16,4.29)
\qbezier(10.16,4.29)(10.92,4.00)(12.00,4.00)
\qbezier(12.00,4.00)(13.08,4.00)(13.84,4.29)
\qbezier(13.84,4.29)(14.60,4.59)(14.60,5.00)
\qbezier(25.60,5.00)(25.60,5.41)(24.84,5.71)
\qbezier(24.84,5.71)(24.08,6.00)(23.00,6.00)
\qbezier(23.00,6.00)(21.92,6.00)(21.16,5.71)
\qbezier(21.16,5.71)(20.40,5.41)(20.40,5.00)
\qbezier(20.40,5.00)(20.40,4.59)(21.16,4.29)
\qbezier(21.16,4.29)(21.92,4.00)(23.00,4.00)
\qbezier(23.00,4.00)(24.08,4.00)(24.84,4.29)
\qbezier(24.84,4.29)(25.60,4.59)(25.60,5.00)
\put(6.80,5.00){\makebox(0,0){\footnotesize $a_1$}}
\put(28.20,5.00){\makebox(0,0){\footnotesize $a_2$}}
\linethickness{0.5mm}
\put(0,0){\line(0,1){36}}
\put(0,0){\line(1,0){12}}
\put(0,36){\line(1,0){12}}
\thinlines
\put(62,0){\framebox(34,36){}}
\put(70,13){\framebox(18,11){$K$}}
\put(76,0){\line(0,1){13}}
\put(76,24){\line(0,1){12}}
\put(76,0){\circle*{1}}
\put(76,36){\circle*{1}}
\put(82,0){\line(0,1){13}}
\put(82,24){\line(0,1){12}}
\put(82,0){\circle*{1}}
\put(82,36){\circle*{1}}
\end{picture}
\caption{Left: a $2$-string link $\sigma$ with the self circles $a_1,a_2$. The external circle $e$ is the boundary of a neighbourhood of the thick arc and of the two ends of the first strand. Right: the string link of a knot $K$, two parallel strands along $K$ with framing zero.}\label{fig:sl}
\end{figure}
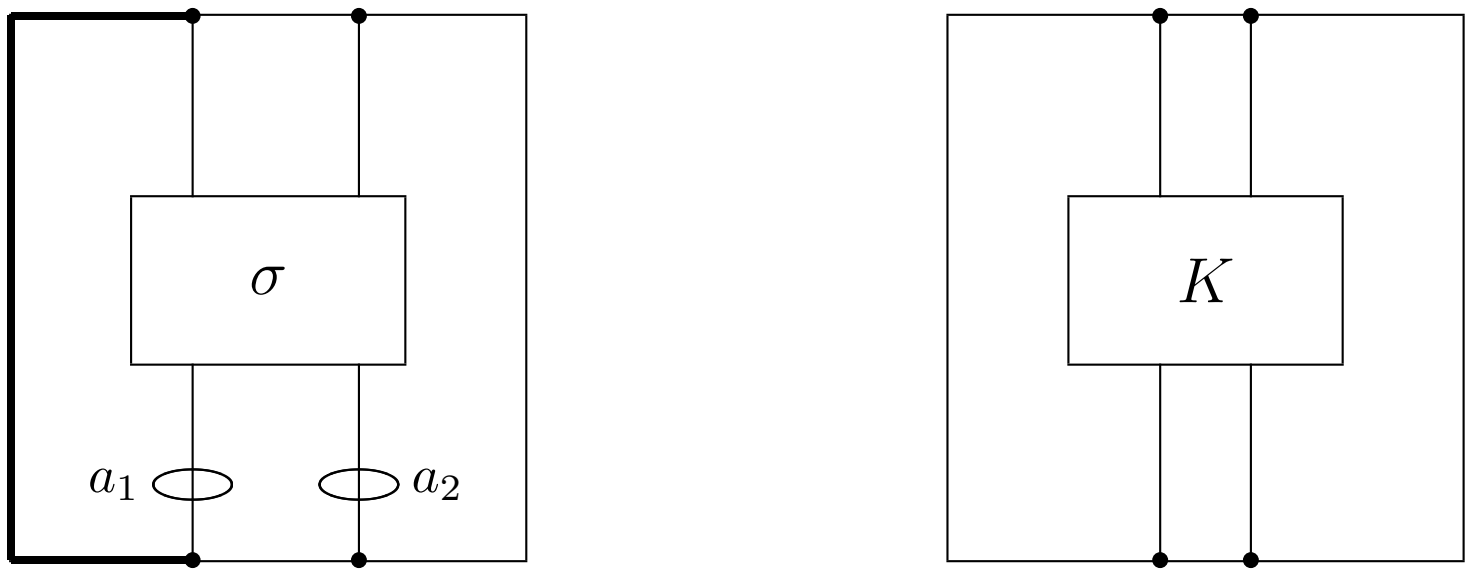

\smallskip
\emph{Step 3: string links.} A \emph{$2$-string link} $\sigma$ consists of two disjoint arcs in the ball $D^2\times I$ that connect two fixed points at the bottom with the same points at the top, as in \cite{HL}. The trivial one is denoted by $1$. Let $H(\sigma)$ be its exterior. Its boundary is a sphere with four holes, together with two annuli around the strands, so it has genus two. It has a natural marking (Figure~\ref{fig:sl}):
\begin{itemize}
\item the self circles $a_1,a_2$ are the meridians of the two strands at the bottom;
\item for the external circle, connect the two ends of the first strand by the arc on $\partial(D^2\times I)$ that goes straight up on the left side. The boundary of a neighbourhood of this arc and of the two ends is $e$.
\end{itemize}
So $e$ separates the first strand from the second one on $\partial H(\sigma)$. If $\lambda_1\in\pi_1(H(\sigma))$ is the longitude of the first strand, closed up along the arc, then $e$ is the commutator $[a_1,\lambda_1]$, up to conjugation and orientation. For the trivial string link $\lambda_1=1$, and $e$ bounds a disk between the two strands.

A knot $K$ gives a $2$-string link: take two parallel strands along the long knot $K$ in its framing zero. We denote it by $K$ again. Then
\[
H(K)=(\text{pair of pants}\times I)\cup E(K),
\]
where the exterior $E(K)$ is glued along the circle around both strands, which is the meridian of $K$. Here $\lambda_1$ is the longitude of $K$, up to powers of $a_1$, and $S^1\times H(K)$ is the \emph{knot bar} of \cite{X}. Another example is the full twist $\beta$ of two strands, with a suitable sign. Here $\lambda_1$ is $a_2$ up to conjugation and powers of $a_1$, so $e=[a_1,a_2]$, and $H(\beta)$ is the product $\Sigma_{1,1}\times I$ of Step 2. In this sense all three bars $S^1\times H$ come from string links.

\begin{definition}\label{def:X}
For two $2$-string links $\sigma_0,\sigma_1$ let $W(\sigma_0,\sigma_1)$ be the manifold $O$ with the four bars attached, where $S^1\times H(\sigma_0)$ is the bar $03$ and $S^1\times H(\sigma_1)$ is the bar $12$.
\end{definition}

\smallskip
\emph{Step 4: the caps.} The boundary of $W(\sigma_0,\sigma_1)$ consists of the eleven tori of Figure~\ref{fig:O}, thickened, and of the strips of the bars. Each end of a strip is at one of the tori. If we follow strips and thickened tori alternately, we run through four closed circuits, which pass through the tori between the seams
\[
\text{(0)}\ 03,06,57,05;\qquad\text{(1)}\ 13,23;\qquad\text{(2)}\ 14,17,46;\qquad\text{(3)}\ 24,25 .
\]
So $\partial W(\sigma_0,\sigma_1)$ consists of four torus bundles over a circle. The gluing maps in Table~\ref{tab:bars} are chosen such that all four are trivial. Up to sign, the map across a strip with the number $k$ is $T(k)=\left(\begin{smallmatrix}k&1\\-1&0\end{smallmatrix}\right)$ in the bases $(x_r,x_i)$ and $(x_j,x_s)$, and there is one more factor $T(2)$ at each of the tori $13$ and $23$. The four monodromies are, up to conjugation, the negatives of
\[
(T(2)T(1))^2=(T(1)T(2))^2=T(1)^3=T(0)^2=-I .
\]
So the boundary is $\bigsqcup_{j=0}^3T_j^2\times S^1$. Let $m_j$ be the curve $\{*\}\times S^1$ in the $j$-th component. We glue in four caps $T_j^2\times D^2$ such that $m_j$ bounds the disk, and call the closed manifold $X(\sigma_0,\sigma_1)$. The bars, the caps and the corner filling have Euler characteristic zero, and so do the pieces along which they are glued. So $X(\sigma_0,\sigma_1)$ has Euler characteristic $2$, like the bundle we started with. More generally, one can let $m_j+\ell_j$ bound the disk for any $\ell_j\in H_1(T_j^2;\Z)$. We call this a choice of \emph{slopes} of the caps. What follows holds for all slopes.

\begin{table}[ht]
\centering\small
\renewcommand{\arraystretch}{1.15}
\begin{tabular}[t]{@{}clcl@{}}
\toprule
$i$ & legs $r$ & $n_i$ & $x_i$ in $H_1(O)$\\ \midrule
$0$ & $3,6,5$ & $3$ & $x$\\
$1$ & $8,4,7$ & $1$ & $y$\\
$2$ & $9,4,5$ & $1$ & $-2x-y$\\
$3$ & $0,8,9$ & $1$ & $4x+y-2h$\\
$4$ & $1,2,6$ & $2$ & $h$\\
$5$ & $0,2,7$ & $1$ & $-3x-y$\\
$6$ & $0,4,10$ & $1$ & $2h+2x$\\
$7$ & $1,5,11$ & $2$ & $-2x$\\
\bottomrule
\end{tabular}\qquad
\begin{tabular}[t]{@{}cll@{}}
\toprule
bar & strips within a seam & strips between seams\\ \midrule
$03$ & $0:3,6\ (2)$;\ \ $3:8,9\ (1)$ & $0:5\sim3:0\ (1)$\\
$12$ & $1:4,7\ (1)$;\ \ $2:4,5\ (0)$ & $1:8\sim2:9\ (1)$\\
$45$ & $4:1,6\ (1)$;\ \ $5:0,7\ (2)$ & $4:2\sim5:2\ (0)$\\
$67$ & & $6:0\sim7:5\ (1)$\\
     & & $6:4\sim7:1\ (1)$\\
     & & $6:10\sim7:11\ (1)$\\
\bottomrule
\end{tabular}
\medskip
\caption{The gluing data of \cite[Sec.~2]{X}. Left: the seams. A \emph{leg} $r$ of seam $i$ is a boundary torus, or the torus around the exceptional fibre ($r=10,11$), with a second curve $x_r$ on it. For $r\le7$ this is the fibre of the neighbouring seam $r$. The others are $x_8=\frac12(x_1+x_3)$, $x_9=\frac12(x_2+x_3)$, $x_{10}=\frac12x_6$ and $x_{11}=\frac12x_7$ in $H_1(O)$, which is free on $x,y,h$. In each seam $\sum_rx_r=n_ix_i$. Right: a strip from leg $r$ of seam $i$ to leg $s$ of seam $j$ with the number $k$ identifies $x_i$ with $\pm x_j$ and $x_r$ with $\pm(kx_j-x_s)$, with the sign $+$ in the bar $03$ and for the strips within a seam, and $-$ otherwise. The last strip $6:10\sim7:11$ is not in the boundary.}\label{tab:bars}
\end{table}

\subsubsection{Why the result is a homotopy $4$-sphere}\label{sec:why}
We explain the computation of the fundamental group, since we use it again for crossing changes. Let $A$ be the image of $\pi_1(O)$ in $\pi_1(W(\sigma_0,\sigma_1))$. The hard part is the following.

\begin{lemma}[{\cite[Lemma 2.1]{X}}]\label{lem:abel}
The group $A$ is abelian.
\end{lemma}
We do not repeat the proof. It uses only the bars $45$ and $67$: the bar $67$ forces the squares of the meridians of the holes $p$ and $q$ to be equal, which leaves an abelian subgroup of index at most two in $A$, and the bar $45$ then forces these meridians into the subgroup. In particular the string links play no role in it.

Given this, $A$ is a quotient of $H_1(O)$, and we can compute with Table~\ref{tab:bars}. A strip within seam $i$ from leg $r$ to leg $s$ gives a loop $t$ in $W(\sigma_0,\sigma_1)$ with
\begin{equation}\label{eq:strip}
t\,x_i\,t^{-1}=x_i,\qquad t\,x_r\,t^{-1}=kx_i-x_s .
\end{equation}
The first equation holds because $x_i$ is the circle factor of the bar, and commutes with every loop in it.
\begin{itemize}
\item \emph{Seam $5$.} In the product bar $45$ the loop $t$ can be pushed to the other end of the bar. Since $A$ is abelian, $t$ then commutes also with $x_2$, and hence with $x_0=x_2-x_5$. So (\ref{eq:strip}) gives $x_0=2x_5-x_7$, that is, $5x+2y=0$. If we put $s=x_2$, then $x=2s$, $y=-5s$ and $x_5=-s$.
\item \emph{Seam $2$.} Here $t$ commutes with $x_2=s$, and takes $x_4=h$ to $-x_5=s$. So $h=s$, and $A$ is generated by $s$.
\item \emph{Seam $3$.} Here $t$ commutes with $x_3=4x+y-2h=s$, and so with all of $A$. Hence $x_8=x_3-x_9$. Since $x_0+x_8+x_9=x_3$, we get $x_0=0$, that is, $2s=0$.
\item \emph{Bar $67$.} Now $x_7=x_{11}=0$, and the last strip takes $x_{10}=h+x=3s$ to $\pm(x_7-x_{11})=0$. So $3s=0$.
\end{itemize}
Hence $s=0$ and $A=1$. The string links enter this argument only through the fact that the loops in the bars $03$ and $12$ commute with the circle factor.

So every loop in $O$ is trivial in $W(\sigma_0,\sigma_1)$. This includes the circle factors and the self circles of all bars, and the curves in the tori $T_j^2$. In the bar $S^1\times H(\sigma_i)$ the self circles are meridians of the two strands. They normally generate $\pi_1(H(\sigma_i))$, since the ball is simply connected. So the bars contribute nothing either. What is left is the fundamental group of the graph with one vertex for $O$, four vertices for the bars, and two edges from $O$ to each bar. It is free of rank four, with one generator $t_{ij}$ for each bar $ij$, a loop that leaves $O$ through seam $j$ and comes back through seam $i$. Reading off the four circuits one finds that, up to inverses and the choice of base paths,
\[
m_0=t_{67}t_{03},\qquad m_1=t_{12},\qquad m_2=t_{67},\qquad m_3=t_{45},
\]
which is again a basis. We state the result as our first Input.

\begin{fact}[{\cite[Lemma 2.1, Thm.~2.2, Prop.~2.3]{X}}]\label{in:X}
In $W(\sigma_0,\sigma_1)$, the exterior of the caps, the image of $\pi_1(O)$ is trivial. The group $\pi_1(W(\sigma_0,\sigma_1))$ is free, freely generated by the four meridians $m_0,\dots,m_3$ of the caps, and the curves in the fibres $T_j^2$ of the caps are trivial in it. The proof that the image of $\pi_1(O)$ is trivial uses about the bars $03$ and $12$ only that loops in a bar commute with its circle factor.
\end{fact}
In \cite{X} this is stated for the bars $S^1\times H$ with any $H$ as in Step 2 whose self circles normally generate $\pi_1(H)$. So it applies to string links. Filling in the caps kills the basis $m_0,\dots,m_3$. So $X(\sigma_0,\sigma_1)$ is simply connected with Euler characteristic $2$, and it is a homotopy $4$-sphere for \emph{all} pairs of $2$-string links.

From now on we fix the slopes of the caps. The next two statements say when $X(\sigma_0,\sigma_1)$ is standard and when it is not. The first one is proved in Section~\ref{sec:trivial}.

\begin{theorem}\label{in:collapse}
Given Input~\ref{in:X}, if $\sigma_0$ or $\sigma_1$ is the trivial string link, then $X(\sigma_0,\sigma_1)\cong S^4$. This holds for all slopes of the caps.
\end{theorem}

\begin{fact}[{\cite[Thm.~1.1]{X}}]\label{in:exotic}
For suitable satellite knots $K_0,K_1$ the sphere $X(K_0,K_1)$ is not diffeomorphic to $S^4$.
\end{fact}
The satellite knots in \cite{X} have torus knots $T(2,p)$ as companions, for certain primes $p$. The proof uses the skein lasagna module, which is built from Khovanov homology. In $S^4$ every surface is equivalent to a multiple of the empty surface in this module. In $X(K_0,K_1)$ let $T$ be the core torus of the cap $0$, and take $j$ pairs of parallel copies of $T$ with opposite orientations, for $j=0,1,2,\dots$ It is shown in \cite{X} that these surfaces are linearly independent. We do not use this proof.

\subsubsection{Crossing changes are torus surgeries}
\begin{theorem}\label{thm:cross}
Given Input~\ref{in:X}, let $c_1,\dots,c_n$ be crossing circles for $n$ crossings of $\sigma_0$ and $\sigma_1$, with disjoint crossing disks. In $X(\sigma_0,\sigma_1)$ the tori $S^1\times c_i$, with directions the longitudes of the $c_i$, form a $\pi_1$-null link. Surgery of multiplicity $\pm1$ on $S^1\times c_i$ changes the $i$-th crossing.
\end{theorem}
\begin{proof}
A crossing change is $\pm1$ surgery on $c_i$. Times $S^1$, it is the torus surgery with new meridian $\mu_i\pm\lambda_i$, where $\lambda_i$ is the longitude given by the crossing disk.

Let $H_i'$ be the exterior of $\sigma_i$ and of the crossing circles in its ball. The complement of the tori is built like $X(\sigma_0,\sigma_1)$, with $S^1\times H_i'$ in the two bars. The proof of Input~\ref{in:X} still applies, since every loop in $H_i'$ commutes with the circle factor. So the image of $\pi_1(O)$ is trivial, and with it the self circles and the circle factors. Each bar group becomes the group of the complement of the crossing circles in a ball. These circles bound disjoint disks, so they form an unlink. Its group is free on the $\mu_i$, and $\lambda_i=1$ in it.
\end{proof}

\begin{theorem}\label{thm:product}
Given Input~\ref{in:X}, let $v$ be an invariant of finite type of degree $\le d$ with values in a field. Then
\[
v\bigl(X(\sigma_0,\sigma_1)\bigr)=v(S^4)+\sum_i f_i(\sigma_0)\,g_i(\sigma_1),
\]
where $f_i,g_i$ are Vassiliev invariants of $2$-string links that vanish on the trivial string link, each of degree $\ge1$, and $\deg f_i+\deg g_i\le d$.
\end{theorem}
\begin{proof}
By Theorem~\ref{thm:cross} and Lemma~\ref{lem:mult} an alternating sum over $d+1$ crossings is an element of $\cF_{d+1}$. So $(\sigma_0,\sigma_1)\mapsto v(X(\sigma_0,\sigma_1))$ is a Vassiliev invariant of pairs of total degree $\le d$, that is, a sum of products of invariants with total degree $\le d$. By Theorem~\ref{in:collapse} it has the constant value $v(S^4)$ if one entry is trivial. Subtract these values.
\end{proof}

\vspace{0pt plus 5\baselineskip}\penalty-200\vspace{0pt plus -5\baselineskip}
\begin{corollary}\label{cor:first}
Given Input~\ref{in:X}:
\begin{enumerate}[label=(\alph*)]
\item No invariant of degree $\le1$ distinguishes any $X(\sigma_0,\sigma_1)$ from $S^4$. In degree $2$ the only possible term is $\gamma\,\lk(\sigma_0)\lk(\sigma_1)$ with a constant $\gamma$.
\item If the characteristic is zero, an invariant that distinguishes one of the exotic examples $X(K_0,K_1)$ of \cite{X} from $S^4$ has degree at least $6$.
\end{enumerate}
\end{corollary}
\begin{proof}
(a) Invariants of degree one that vanish on the trivial $2$-string link are multiples of the linking number. (b) For parallel strands along $K$ with framing zero, such invariants of degree $\le2$ are multiples of $a_2(K)$. The knots used in \cite{X} are satellites with winding number $0$ of the torus knots $T(2,p)$, and if we replace $T(2,p)$ by the unknot we get the unknot \cite[Sec.~3.1]{X}, see also Figure~\ref{fig:Kp}. The Alexander polynomial of a satellite with winding number $0$ does not depend on the companion. So it is $1$ for these knots, and $a_2=0$. So both factors have degree at least $3$.
\end{proof}

We conjecture that there is an inverse construction to transport finite type invariants of homology 3-spheres to homotopy 4-spheres.

\subsubsection{An exotic torus}\label{sec:exotictorus}
Let $c$ be the circle around the two strands of the trivial string link in the first bar, and let $T(K_1)\subset X(1,K_1)\cong S^4$ be the torus $S^1\times c$. Then $X(K_0,K_1)$ is obtained from $S^4$ by replacing $\nu T(K_1)$ by $S^1$ times the exterior of $K_0$. So the exotic spheres of \cite{X} come from single tori in $S^4$.

\begin{theorem}\label{thm:torus}
Given Inputs~\ref{in:X}, \ref{in:exotic} and Conway's theorem \cite[Thm.~1.1]{Co}, the torus $T(K_1)\subset S^4$ is topologically unknotted and smoothly knotted.
\end{theorem}
\begin{proof}
As in Theorem~\ref{thm:cross}, the image of $\pi_1(O)$ in $\pi_1(S^4\setminus T(K_1))$ is trivial. The bar with $K_1$ then contributes nothing, and the bar with $c$ contributes $\Z$, generated by the meridian. The relations of the caps express the remaining generators through it. So the group is $\Z$. By \cite[Thm.~1.1]{Co} a locally flat torus in $S^4$ with group $\Z$ is topologically unknotted.

Suppose that $T(K_1)=S^1\times c$ is smoothly unknotted. The unknotted torus is an orbit of a linear action of $T^2$ on $S^4$, which acts by translations on a tube around it, see the proof of \cite[Lemma~G.7]{AC}. The orbits of the action and the push-offs of the factor $S^1$ are both null-homologous in the complement of the torus, so the product structures of the tube agree in this direction. Take the circle subgroup that acts along the factor $S^1$ of $S^1\times c$. Its action on the complement of the tube extends to $S^1\times E(K_0)$ by rotation of the factor $S^1$. So $X(K_0,K_1)$ has an effective smooth circle action. By Fintushel and Pao \cite{Fi,Pa}, together with the Poincar\'e conjecture in dimension three, a homotopy $4$-sphere with such an action is diffeomorphic to $S^4$. This contradicts Input~\ref{in:exotic}.
\end{proof}

\subsubsection{Three constructions, each by surgery on one torus in $S^4$}\label{sec:onetorus}
We know of three constructions of exotic $4$-spheres. The one of \cite{X} is detected by skein lasagna modules, and those of \cite{E} and \cite{AC} by counts of non-abelian monopoles. We now point out that all three have the same form: the exotic spheres are obtained by \emph{surgery on a single torus in $S^4$}. For the sphere of \cite{AC} this is shown there. For the spheres of \cite{X} it is Theorem~\ref{thm:onetorus}, and for the sphere of \cite{E} it is Theorem~\ref{in:E}. To our knowledge both are new.

\smallskip
\emph{The spheres $X(K_0,K_1)$.} By Section~\ref{sec:exotictorus} we can take the torus $T(K_1)=S^1\times c$, where $c$ is the circle around the two strands of the trivial string link, and glue in $S^1$ times the exterior of $K_0$. This operation is the knot surgery of \cite{FS}. But for the knots in \cite{X} one can do better: \emph{one ordinary torus surgery is enough}.

To state this, let $K$ be a knot and $c'$ an unknotted circle that bounds a disk $D$ which meets $K$ transversally, such that $\lk(c',K)=0$. For $q\in\Z$ let $K^{(q)}$ be the knot obtained from $K$ by $q$ full twists along $D$. We say that $K$ is \emph{unknotted by $m$ full twists along $c'$} if $K^{(m)}$ is the unknot.

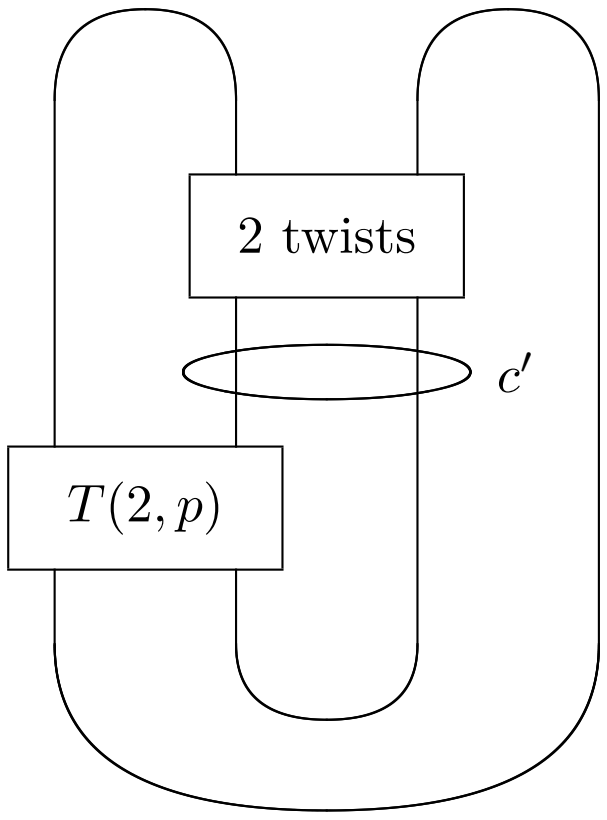
\begin{figure}[ht]
\centering
\setlength{\unitlength}{1mm}
\begin{picture}(60,58)(0,-4)
\qbezier(10,44)(10,50)(16,50)\qbezier(16,50)(22,50)(22,44)
\qbezier(34,44)(34,50)(40,50)\qbezier(40,50)(46,50)(46,44)
\qbezier(22,8)(22,3)(28,3)\qbezier(28,3)(34,3)(34,8)
\qbezier(10,8)(10,-3)(28,-3)\qbezier(28,-3)(46,-3)(46,8)
\put(19,31){\framebox(18,8){\footnotesize $2$ twists}}
\put(7,13){\framebox(18,8){\footnotesize $T(2,p)$}}
\put(10,21){\line(0,1){23}}
\put(10,8){\line(0,1){5}}
\put(22,39){\line(0,1){5}}
\put(22,21){\line(0,1){10}}
\put(22,8){\line(0,1){5}}
\put(34,39){\line(0,1){5}}
\put(34,8){\line(0,1){23}}
\put(46,8){\line(0,1){36}}
\qbezier(37.50,26.00)(37.50,26.75)(34.72,27.27)
\qbezier(34.72,27.27)(31.94,27.80)(28.00,27.80)
\qbezier(28.00,27.80)(24.06,27.80)(21.28,27.27)
\qbezier(21.28,27.27)(18.50,26.75)(18.50,26.00)
\qbezier(18.50,26.00)(18.50,25.25)(21.28,24.73)
\qbezier(21.28,24.73)(24.06,24.20)(28.00,24.20)
\qbezier(28.00,24.20)(31.94,24.20)(34.72,24.73)
\qbezier(34.72,24.73)(37.50,25.25)(37.50,26.00)
\put(40.5,26){\makebox(0,0){\footnotesize $c^\prime$}}
\end{picture}
\caption{The knot $K(p)$ of \cite{X}. In the upper box the second and the third strand have two full twists. In the lower box the first and the second strand run parallel along the torus knot $T(2,p)$, with framing zero. Removing the two full twists by surgery on $c'$ gives the unknot.}\label{fig:Kp}
\end{figure}

\begin{theorem}\label{thm:onetorus}
Given Input~\ref{in:X}, let $K_0$ be a knot that is unknotted by $m$ full twists along a circle $c'$ with $\lk(c',K_0)=0$, and let $\sigma_1$ be a $2$-string link.
\begin{enumerate}[label=(\alph*)]
\item There is a torus $T'\subset S^4$ with a $\pi_1$-null direction such that surgery of multiplicity $\pm m$ on $T'$ gives $X(K_0,\sigma_1)$. The other spheres in the sequence of $T'$ are the $X(K_0^{(q)},\sigma_1)$, $q\in\Z$.
\item $\pi_1(S^4\setminus T')\cong\Z$. So $T'$ is topologically unknotted, given \cite[Thm.~1.1]{Co}.
\item If $X(K_0,\sigma_1)$ is not diffeomorphic to $S^4$, then $T'$ is smoothly knotted.
\end{enumerate}
All this holds for the exotic spheres $X(K_0,K_1)$ of \cite{X}, with $m=\pm2$.
\end{theorem}
\begin{proof}
(a) Take the two parallel strands along $K_0$ in the ball so close to $K_0$ that $c'$ is disjoint from them. Twisting along $D$ does not change the ball, and it carries the two strands to two parallel strands along $K_0^{(q)}$. It changes the framing by $\pm q\,\lk(c',K_0)^2=0$. So these are again parallel strands with framing zero, and the result is the string link of $K_0^{(q)}$. For $q=m$ it is the string link of the unknot with framing zero, that is, the trivial string link. The twists take place in the interior of the ball, and the marking of the boundary does not change.

On the exteriors, $q$ full twists along $D$ are the surgery on $c'$ with coefficient $\pm1/q$. Times $S^1$, they are the torus surgery of multiplicity $\pm q$ on $S^1\times c'$, whose direction is the longitude $\lambda$ of $c'$ given by $D$. So the $X(K_0^{(q)},\sigma_1)$ are the spheres in the sequence of $S^1\times c'\subset X(K_0,\sigma_1)$. We now start the sequence at $q=m$. There we have $X(1,\sigma_1)\cong S^4$ by Theorem~\ref{in:collapse}. Let $T'\subset S^4$ be the torus $S^1\times c'$ in it. Going back from $q=m$ to $q=0$ is surgery of multiplicity $\pm m$ on $T'$. That the direction is $\pi_1$-null is shown in (b).

(b) The complement of $T'$ is built like $X(1,\sigma_1)$, with $S^1$ times the exterior of the trivial string link \emph{and} of $c'$ in the bar $03$. As in the proof of Theorem~\ref{thm:cross}, the image of $\pi_1(O)$ is trivial, and with it the self circles and the circle factors. So the bar $03$ contributes the group of the complement of $c'$ in the ball. Since $c'$ is an unknotted circle, this is $\Z$, generated by the meridian of $c'$, and $\lambda=1$ in it. The bar $12$ contributes nothing, and the relations of the caps express the remaining generators $t_{ij}$ through the meridian. So the group is generated by the meridian, and it is $\Z$ by Alexander duality. By \cite[Thm.~1.1]{Co} the torus is topologically unknotted.

(c) By \cite[Lemma~G.7]{AC} every surgery on the smoothly unknotted torus that gives a homology sphere gives $S^4$.

It remains to look at the knots of \cite{X}. The knot $K(p)$ of \cite[Sec.~3.1]{X} is shown in Figure~\ref{fig:Kp}. Let $c'$ be the circle around the second and the third strand at the box with the two full twists. If we go along the knot, the two strands are passed in opposite directions. So $\lk(c',K(p))=0$. Now remove the two full twists by twisting along the disk of $c'$. Then the two parallel strands in the lower box are joined directly by the cap above it. So we can pull this cap back along the torus knot, and we get the unknot.
\end{proof}

So the spheres of \cite{X} have the same form as those of Section~\ref{sec:part2}: each of them lies in a sequence of homotopy $4$-spheres that starts at $S^4$ and comes from a $\pi_1$-null torus with group $\Z$. By Proposition~\ref{prop:lines} every rational finite type invariant is a polynomial in $q$ on this sequence.

\smallskip
\emph{The sphere $E$ of \cite{E}.} It is built in the same way as in Section~\ref{sec:openai}, from another fixed piece with eight seams, four bars and four caps \cite[Sec.~4]{E}. Three of the bars are circle times pair of pants times $I$. The fourth is the product bar $S^1\times\Sigma_{1,1}\times I$, that is, the bar $S^1\times H(\beta)$ of the full twist $\beta$. If we take the trivial string link instead, we get the standard sphere.

\begin{theorem}\label{in:E}
Let $E_0'$ be the manifold with the bar $S^1\times H(1)$ in place of $S^1\times H(\beta)$. Then $E_0'\cong S^4$. Let $c$ be the circle around the two strands of the trivial string link. Then $E$ is obtained from $S^4$ by surgery of multiplicity $\pm1$ on the torus $S^1\times c\subset E_0'\cong S^4$. Given that $E$ is exotic \cite{E}, this torus is smoothly knotted.
\end{theorem}
The proof is in Section~\ref{sec:trivial}. The first statement uses only the gluing data in \cite[Sec.~4]{E}.

\smallskip
\emph{The sphere of \cite{AC}.} It is obtained from $S^4$ by one surgery on a torus $F$ \cite[Thm.~G.1, Cor.~G.2]{AC}. This is the starting point of Section~\ref{sec:part2}.

\smallskip
Table~\ref{tab:onetorus} is a summary. In the first two lines the torus is $S^1$ times an unknotted circle in the exterior of the trivial string link.

\begin{table}[ht]
\centering\small
\renewcommand{\arraystretch}{1.25}\setlength{\tabcolsep}{5pt}
\begin{tabular}{@{}lllll@{}}
\toprule
exotic sphere & torus in $S^4$ & multiplicity & given & detected by\\ \midrule
$X(K_0,K_1)$ of \cite{X} & $S^1\times c'$ in $X(1,K_1)$ & $\pm2$ & Input~\ref{in:X} & skein lasagna\\
$E$ of \cite{E} & $S^1\times c$ in $E_0'$ & $\pm1$ & \cite{E} & monopoles\\
$\Sigma_1$ of \cite{AC} & $F$ & $1$ & \cite{AC} & monopoles\\
\bottomrule
\end{tabular}
\medskip
\caption{Three constructions of exotic $4$-spheres, each by surgery on one torus in $S^4$.}\label{tab:onetorus}
\end{table}

That all three constructions are surgery on a single torus is interesting because it hints at a unification of the gauge theory approach and the skein lasagna module approach. Both are about smoothly knotted tori in $S^4$. We see one more hint. The surfaces that are used in \cite{X} are parallel copies of one torus, and parallel copies of one torus are also what the finite type condition is about, since surgery of multiplicity $q$ is surgery on $|q|$ parallel copies. So finite type invariants should be the common ground: we believe that the invariants from both approaches can be expanded into finite type invariants, as the quantum invariants of homology $3$-spheres can. While this is not yet known, we plan to pursue such an expansion in the future.

\subsection{Trivial string links and \texorpdfstring{$S^4$}{S4}: proofs of Theorems~\ref{in:collapse} and~\ref{in:E}}\label{sec:trivial}

In this section we prove Theorems~\ref{in:collapse} and~\ref{in:E}. The idea is the following. If a string link is trivial, its external circle bounds a disk. We push this disk through the caps, and get many disjoint solid tori outside of the fixed piece. They make it possible to change the other string link, and in the end they cut everything outside of the fixed piece into copies of $S^1\times B^3$. What remains is a small link in $S^3$. We work with the notation of Section~\ref{sec:openai}.

\subsubsection{Compressing the tori}
The eleven tori along which the seams meet are called \emph{slots}, and the slot between seams $i$ and $j$ is denoted by $ij$. The circuit $(j)$ passes through certain slots and strips. All tori $T^2\times\{*\}$ in these slots and strips are parallel to the fibre $T_j^2$ of the cap $j$, and lie in its boundary $T_j^2\times S^1$. Let $Z$ be the union of the bars, the caps and collars of the slots, so $X=O\cup Z$.

We say that the circuit $(j)$ is \emph{compressed with class $K$} if there is a solid torus $R\subset Z$ which meets the cap $j$ exactly in $\partial R=T_j^2\times\{\theta\}$, and whose meridian is the primitive class $K$ in $H_1(T_j^2)$.

\begin{lemma}\label{lem:push}
Let the circuit $(j)$ be compressed with class $K$ by $R$. Then a neighbourhood of the cap $j$ and $R$ is a copy of $S^1\times B^3$. In it any finite number of the tori $T_j^2\times\{\theta'\}$, $\theta'\ne\theta$, bound disjoint solid tori $S^1\times D^2$ with meridian $K$. They cut $S^1\times B^3$ into copies of $S^1\times B^3$.
\end{lemma}
\begin{proof}
Write $T_j^2=S^1\times K$, such that $R=S^1\times D$ with $\partial D=K$. Then the neighbourhood is $S^1$ times $(K\times D^2)\cup(D\times I)$. This is a solid torus with a $2$-handle along a longitude, so it is a ball $B^3$. The circles $K\times\{\theta'\}$ are parallel circles on its boundary sphere. They bound disjoint disks in the ball, which cut it into balls.
\end{proof}
The class $K$ is seen in each slot in the basis given by the fibres of the two seams. If we know it in one slot, we find it in the others with Table~\ref{tab:bars}. The slopes of the caps play no role.

\begin{lemma}\label{lem:rules}
\begin{enumerate}[label=(\alph*)]
\item If the bar $S^1\times H(\sigma)$ belongs to the trivial string link, the circuit of its external strip is compressed, and the class is the external circle $e$.
\item Let one self strip of a bar $S^1\times H$ be on a compressed circuit whose class is a section, that is, has intersection number $\pm1$ with the fibre. Then we can choose the product structure of the bar such that the class is the self circle. If $H=\Sigma_{1,1}\times I$ or $H=H(\sigma)$, the circuit of the external strip is then compressed with class $e$.
\item Let two of the three strips of a bar of the form (circle times pair of pants) $\times I$ be on compressed circuits, one with a section as class, and the other one with a section or with the fibre. Then the circuit of the third strip is compressed. The same is true for the bar $67$ if one of its two strips is on a compressed circuit whose class is a section of the seam.
\end{enumerate}
In (b) and (c) the new solid torus can be chosen disjoint from any given finite number of the solid tori of Lemma~\ref{lem:push} for the old circuits.
\end{lemma}
\begin{proof}
(a) Take $R=S^1\times\Delta$, where $\Delta$ is the disk in $H(1)$ between the two strands.

(b) A homomorphism $\pi_1(H)\to\Z$ gives a shear of $S^1\times H$. It vanishes on $e$, and it can have any value on the self circles, which are part of a basis of $H_1(H)$. This proves the first statement. The self circle lies in one of the two punctured tori in $\partial H$. Cut this punctured torus along the self circle and glue in two parallel copies of the disks of Lemma~\ref{lem:push}. We get a disk $\Delta'$ with boundary $e$, and we push its interior into $H$. Take $R=S^1\times\Delta'$.

(c) Let $M$ be the seam in the middle of the bar, that is, circle times pair of pants, or for the bar $67$ circles over an annulus with one exceptional fibre of order two. Glue the solid tori of Lemma~\ref{lem:push} to $M$. A section fills a hole of the base. So we get circles over a disk with one exceptional fibre of order two, a solid torus, or, from two sections, circles over a disk, a solid torus. If the first class is the fibre, the vertical annulus from this hole to the remaining one becomes a disk, and filling the remaining section gives a solid torus whose meridian is the fibre. In each case this is $R$.
\end{proof}

\subsubsection{Proof of Theorem~\ref{in:collapse}: the string link \texorpdfstring{$\sigma_1$}{sigma1} does not matter if \texorpdfstring{$\sigma_0=1$}{sigma0=1}}\label{sec:step1}
Let $\sigma_0=1$. We compress three circuits one after the other. Table~\ref{tab:classes} shows the classes in the slots, up to sign. They are computed with Table~\ref{tab:bars}.
\begin{itemize}
\item Circuit $(0)$ is compressed by Lemma~\ref{lem:rules}(a) for the bar $03$.
\item The self strip of the bar $45$ at seam $5$ is on the circuit $(0)$, and the class $x_5-x_0$ is a section. By Lemma~\ref{lem:rules}(b) the circuit $(3)$ is compressed.
\item The strip $6{:}0\sim7{:}5$ of the bar $67$ is on the circuit $(0)$, and $x_0$ is a section of seam $6$. By Lemma~\ref{lem:rules}(c) the circuit $(2)$ is compressed.
\end{itemize}

\begin{table}[ht]
\centering\small
\renewcommand{\arraystretch}{1.2}
\begin{tabular}{@{}cll@{}}
\toprule
circuit & slots and classes & obtained from\\ \midrule
$(0)$ & $03:x_0$;\ \ $06:x_0$;\ \ $57:x_5-x_7$;\ \ $05:x_5-x_0$ & disk in the bar $03$\\
$(1)$ & $13:x_8$;\ \ $23:x_9-x_2$ & disk in the bar $12$\\
$(2)$ & $46:x_6-2x_4$;\ \ $17:x_7-2x_1$;\ \ $14:x_1+x_4$ & circuit $(0)$ and the bar $67$\\
$(3)$ & $24:x_2-x_4$;\ \ $25:x_2+x_5$ & circuit $(0)$ and the bar $45$\\
\bottomrule
\end{tabular}
\medskip
\caption{The classes $K$ of the compressed circuits of $X(1,1)$ in the slots, up to sign.}\label{tab:classes}
\end{table}

The self strips of the bar $12$ are on the circuits $(2)$ and $(3)$. The classes are $x_1+x_4$ at seam $1$ and $x_2-x_4$ at seam $2$, and both are sections. So we can choose the product structure of $S^1\times H(\sigma_1)$ such that they are the self circles $a_1$ and $a_2$. By Lemma~\ref{lem:push} there are disjoint solid tori $S^1\times D_1$ and $S^1\times D_2$ outside of the bar with $\partial D_i=a_i$. Together with the bar they form
\[
U=S^1\times\bigl(H(\sigma_1)\cup\text{two $2$-handles along }a_1,a_2\bigr).
\]
The manifold in the bracket is the exterior of two arcs in a ball which are cut near one end, so it is a ball. The complement of $U$ in $X(1,\sigma_1)$ does not depend on $\sigma_1$. The boundary of $H(\sigma_1)$ with its marking does not depend on $\sigma_1$ either, and a diffeomorphism between the boundaries of two balls extends to the balls. Hence
\[
X(1,\sigma_1)\cong X(1,1)\qquad\text{for all }\sigma_1 .
\]

\subsubsection{The case \texorpdfstring{$\sigma_0=\sigma_1=1$}{of two trivial string links}}\label{sec:step2}
Now the circuit $(1)$ is compressed too, by Lemma~\ref{lem:rules}(a) for the bar $12$. By Lemma~\ref{lem:push} the eleven slots bound eleven disjoint solid tori in $Z$, with the classes of Table~\ref{tab:classes}.

\begin{lemma}\label{lem:pieces}
These solid tori cut $Z$ into eight copies of $S^1\times B^3$, one for each seam.
\end{lemma}
\begin{proof}
By Lemma~\ref{lem:push} the caps are cut into pieces $S^1\times D^2\times I$, one for each strip. So we have to look at the bars, with such pieces glued to their strips. Each bar is cut into two halves by the solid torus $R$ which it contains by the construction above.

A half of the bar $67$ is a solid torus times $I$. In the other three bars, a half is $S^1$ times (annulus $\times I$), where the seam with its external leg filled is on one side, and the self strip is on the other side. If the class at the self strip is a section, it fills the annulus to a disk, and we get $S^1\times D^2\times I$. If the class is the fibre $S^1$, we get $D^2\times$ annulus. Both are $S^1\times B^3$. In the bar $45$ the half at seam $5$ is $S^1$ times the region between the punctured torus in $\partial H$ and the disk $\Delta'$, and this is $S^1\times B^3$ as well. The class is the fibre at seam $0$, and a section at the seams $1,2,3,4,5$.
\end{proof}

So $X(1,1)$ is obtained from $O$ by gluing (solid torus) $\times I$ to the eleven slots, and then eight copies of $S^1\times B^3$. A solid torus times $I$ is a $2$-handle and a $3$-handle. The $2$-handle is attached along a curve $K_s$ in the slot $s$ with the class $K$, with the framing given by the slot. Everything else consists of $3$- and $4$-handles.

We say that a $4$-manifold $P$ \emph{closes to} $X$ if $X$ is obtained from $P$ by gluing boundary sums of copies of $S^1\times B^3$ to the boundary components. We use three facts.
\begin{enumerate}[label=(C\arabic*)]
\item $X$ is determined by $P$, since every diffeomorphism of $\#k\,S^1\times S^2$ extends to $\natural k\,S^1\times B^3$ \cite{LP}.
\item If $P$ closes to $X$, then so does $P$ with $3$-handles attached. For spheres in $\#k\,S^1\times S^2$ are standard up to diffeomorphism \cite{Lau}. By (C1) they bound disjoint balls in $\natural k\,S^1\times B^3$, and the balls cut it into manifolds of the same kind.
\item If $P$ closes to $X$, then so does $P$ with a $2$-handle attached along a trivial circle with framing $0$, since this is $P\,\natural\,S^2\times D^2$.
\end{enumerate}
So $X(1,1)$ is what the manifold $P=O\cup(\text{the eleven $2$-handles})$ closes to. A $2$-handle whose curve is parallel to the curve of another one, with the parallel framing, slides over it and becomes trivial. We can omit it by (C3).

\smallskip
\emph{Filling the holes $p$ and $q$.} The curves $K_{03}$ and $K_{06}$ are both fibres $x_0$ of seam $0$. So we omit $K_{06}$. Adding $3$-handles, we replace the $2$-handle along $K_{03}$ by $D^2\times\tilde S_0$, where $\tilde S_0$ is the base of seam $0$ before the filling of the corner. This fills the holes $p$ and $q$ in all fibres $F$. The filled fibre $\hat F=S^1\times[0,1]$ is an annulus between $y$, at $r=0$, and $z$, at $r=1$. All monodromies become trivial, up to rotations of the hole $y$. So we have
\[
S^1\times P_0\times I ,
\]
where $P_0$ is the pair of pants with boundary circles $A,B,C$. The other curves are in the parts $T_A\times I$, $T_B\times I$, $T_C\times I$ of the boundary, where $T_A=S^1\times A$, and so on. Let $f$ be the class of $S^1$, and denote by $B=x_4$ and $C=x_5$ also the classes of the loops at a point near $z$. Now $x_0=0$, so
\[
x_1=f,\qquad x_2=-f,\qquad x_7=C+f .
\]
We go through the remaining curves. A curve is called \emph{level} if it is a linear curve in some $T\times\{r\}$ with the framing given by this torus. The curves in the slots at $y$ and $z$ are level, at $r=0$ and $r=1$.

\smallskip
\emph{Over $B$.} The class $x_6-2x_4$ of $K_{46}$ is the boundary of the disk in $F$ that contains $p$ and $q$. These holes are filled now, so $K_{46}$ is a trivial circle with framing $0$, and we omit it. The curves $K_{14}$ and $K_{24}$ are level with class $B+f$, at $r=0$ and $r=1$. There is nothing between them, so one of them can be omitted.

\smallskip
\emph{Over $A$.} The leg equation of seam $1$ in Table~\ref{tab:bars} gives $x_8=x_1-x_4-x_7=-B-C$. Since $x_2=-x_1$, we also have $x_9-x_2=\frac12(x_3-x_2)=\frac12(x_3+x_1)=x_8$. So $K_{13}$ and $K_{23}$ are level with the same class, at $r=0$ and $r=1$, and one of them can be omitted.

\smallskip
\emph{Filling $T_A$ and $T_B$.} Attaching a $2$-handle to $S^1\times P_0\times I$ along a level curve in $T_B\times\{\frac12\}$ gives $(S^1\times P_0\cup\text{$2$-handle})\times I$, and with a $3$-handle we get the Dehn filling of $T_B$ times $I$. We do this over $A$ and $B$. Both classes are sections of $S^1\times P_0$, so the result is $V\times I$ with a solid torus $V$, whose core is parallel to $f$. In $H_1(V)$ we have $B+f=0$ and $B+C=0$. So the meridian of $V$ is
\[
\mu=C-f .
\]

\smallskip
\emph{Over $C$.} Here we have five curves, and the curve $K'$ of the $2$-handle of the corner filling. From $r=0$ to $r=1$ they are
\[
\begin{array}{@{}l@{\quad}l@{}}
K_{17}: & \text{level, class }x_7-2x_1=C-f=\mu ,\\
K': & \text{class }x_7+2x_0=C+f=\mu+2f ,\\
K_{57}: & \text{level, class }x_7-x_5=f ,\\
K_{05}: & \text{class }x_5-x_0=C=\mu+f ,\\
K_{25}: & \text{level, class }x_2+x_5=C-f=\mu .
\end{array}
\]
For $K'$ and $K_{05}$ this is seen as follows. $K'$ is on the boundary of a neighbourhood of the track of the filled hole $q$, and it is isotopic to this track. The track is a fibre of the circle fibration of the rotating part, which is a product of a circle and an annulus around $y$. So it is isotopic to a linear curve of class $C+f$ in some torus $T_C\times\{r\}$ inside of $K_{57}$. In the same way $K_{05}$ is isotopic to the track of $p$, a linear curve of class $C$ outside of $K_{57}$. The framings of $K'$ and $K_{05}$ are given by small tori around the tracks and not by $T_C$. We do not need to compute them.

The curves $K_{17}$ and $K_{25}$ bound meridian disks in $V\times\{0\}$ and $V\times\{1\}$, disjoint from everything else, and their framing is $0$. So we omit them. Three curves remain.

\smallskip
\emph{The end of the proof.} The curve $K_{57}$ is parallel to the core of $V$. So its $2$-handle cancels the $1$-handle of $V\times I=S^1\times B^3$, and we get $B^4$. To see the last two curves in $\partial B^4=S^3$, note that
\[
\partial(V\times I)=V\times\{0\}\,\cup\,T_C\times I\,\cup\,V\times\{1\} .
\]
Surgery on the level curve $K_{57}$ of class $f$ in the middle turns this into the connected sum of two manifolds. Each of them is a copy of $V$, together with a solid torus with meridian $f$. Since $\mu$ and $f$ meet once, each is a copy of $S^3$. The curve $K'$ is in the first one, and $K_{05}$ is in the second one. On the torus between the two solid tori with meridians $\mu$ and $f$ they are the curves $\mu+2f$ and $\mu+f$. Both are isotopic to the core of one of the solid tori, so both are unknots. Hence $K'$ and $K_{05}$ form a trivial link of two components in $S^3$.

Let $n'$ and $n$ be their framings. The two $2$-handles give classes in $H_2(X(1,1))$ with self-intersection $n'$ and $n$. By Input~\ref{in:X} $X(1,1)$ is a homotopy sphere, so $n'=n=0$. By (C3) both curves can be omitted. So $B^4$ closes to $X(1,1)$, and $X(1,1)\cong S^4$. With Section~\ref{sec:step1} this proves the theorem for $\sigma_0=1$.

\subsubsection{The case \texorpdfstring{$\sigma_1=1$}{sigma1=1}}\label{sec:step3}
Let $\sigma_1=1$, and let $\sigma_0$ be arbitrary. The circuit $(1)$ is compressed by the disk in the bar $12$. The self strip of the bar $03$ at seam $3$ is on this circuit, and the class $x_8$ is a section. So we can take it to be the self circle $a_2$. By Lemma~\ref{lem:rules}(b) the circuit $(0)$ is compressed with the class $e$ of the bar $03$. By Table~\ref{tab:bars} this is the class $x_0$ in the slot $03$, as in Table~\ref{tab:classes}. The other self strip of the bar, at seam $0$, is on the circuit $(0)$, and there the class is the fibre $x_0$, that is, the circle factor of the bar.

Filling the self circle $a_2$ removes the second strand. So $H(\sigma_0)$ becomes the exterior $E(k)$ of an arc $k$ in the ball, the first strand of $\sigma_0$. Cut it along the disk $\Delta'$, and add the piece $D^2\times a_1\times I$ of the circuit $(0)$ at the self strip at seam $0$. We get
\[
U_k=S^1\times E(k)\,\cup\,D^2\times(a_1\times I),
\]
and the complement of $U_k$ in $X(\sigma_0,1)$ does not depend on $\sigma_0$. The manifold $U_k$ is well known. Let $S(k)=\partial(D^2\times k)$ be the $2$-knot obtained by spinning $k$, in $S^4=\partial(D^2\times B^3)$. Its exterior is $U_k$.

For the trivial arc we have $U_1=S^1\times B^3$. By Section~\ref{sec:step2} its complement in $X(1,1)$ is the complement of the neighbourhood of a circle in $S^4$, so it is $D^2\times S^2$. Hence for all $\sigma_0$
\[
X(\sigma_0,1)\cong U_k\cup D^2\times S^2 .
\]
By Gluck's theorem \cite{Gl} there are at most two such manifolds, $S^4$ and the one obtained from it by the Gluck twist along $S(k)$. The twist of $S^2\times a_1$ rotates $S^2$ once around the axis when we go around $a_1$. It extends to $U_k$: let $g:E(k)\to S^1$ be a map which represents the generator of $H^1(E(k))$ and is the projection to $a_1$ on $a_1\times I$. Then rotate $S^1$, and on the second piece $D^2$, by the angle $g$. So the Gluck twist gives $S^4$ again, and $X(\sigma_0,1)\cong S^4$. This completes the proof of Theorem~\ref{in:collapse}.\qed

\subsubsection{Proof of Theorem~\ref{in:E}}\label{sec:step4}
We use the construction of $E$ in \cite[Sec.~4]{E}. Let $\overline M_{0,5}$ be the moduli space of stable rational curves with five marked points $a,b,c,d,e$. It has ten boundary curves, denoted by pairs of points, and two of them meet if and only if the pairs are disjoint. Blow up the point $ab\cap cd$, and let $E_0$ be the exceptional curve. The fixed piece $N$ is the complement of a neighbourhood of the ten curves. There are eight seams, the circle bundles over pairs of pants
\[
0=ac,\quad1=ad,\quad2=ae,\quad3=bc,\quad4=bd,\quad5=be,\quad6=ce,\quad7=de ,
\]
and twelve slots $04,05,07,13,15,16,23,24,25,37,46,67$. The curve $cd$ gives the slot $25$, and the curve $ab$ gives the slot $67$. The circle around $cd$ is $\frac12(x_2+x_5)$, and the one around $ab$ is $\frac12(x_6+x_7)$. The sections at a slot $ij$ are $x_j$ and $x_i$, or these half sums, and at every seam the sum of the three sections is the fibre. The bars $01$, $26$, $47$ are circle times pair of pants times $I$. The bar $35$ is $S^1\times\Sigma_{1,1}\times I$, and here we take $S^1\times H(1)$ instead. We call the result $E_0'$, and we show that $E_0'\cong S^4$.

\smallskip
\emph{Compressing.} With the gluing data \cite[(4.1)]{E} we find the classes in Table~\ref{tab:classesE}. The first circuit is compressed by the disk in the bar $35$. For the others we use Lemma~\ref{lem:rules}(c). As in Lemma~\ref{lem:pieces}, the twelve solid tori cut the bars and caps into eight copies of $S^1\times B^3$: a half of one of the first three bars is a solid torus times $I$, and at the self strips of the bar $35$ the class is the fibre at seam $3$ and a section at seam $5$. So $E_0'$ is what $N$ with twelve $2$-handles along the curves $K_s$ closes to.

\begin{table}[ht]
\centering\small
\renewcommand{\arraystretch}{1.2}
\begin{tabular}{@{}ll@{}}
\toprule
slots and classes & obtained from\\ \midrule
$23:x_2$;\ \ $46:x_6$;\ \ $67:\frac12(x_6+x_7)$;\ \ $25:\frac12(x_2-x_5)$ & disk in the bar $35$\\
$24:x_2$;\ \ $07:x_7-x_0$;\ \ $16:x_6$ & first circuit and the bar $26$\\
$04:x_0-x_4$;\ \ $13:x_3$;\ \ $37:x_3$ & first two circuits and the bar $47$\\
$05:x_5+x_0$;\ \ $15:x_5-x_1$ & second and third circuit and the bar $01$\\
\bottomrule
\end{tabular}
\medskip
\caption{The classes of the four compressed circuits of $E_0'$, up to sign.}\label{tab:classesE}
\end{table}

\smallskip
\emph{Filling two holes.} Forgetting the point $e$ gives a fibration of $M_{0,5}$ over a pair of pants $P_0$. The fibre is a sphere with four holes $a,b,c,d$. The boundary circles of $P_0$ belong to the partitions $ac|bd$, $ad|bc$ and $ab|cd$. The piece $N$ is this bundle, together with $S^1\times D^2\times I$ for the curve $E_0$. It is glued to the torus between $ab$ and $cd$, and kills the product of the circles around these two curves.

The curves $K_{23}$ and $K_{24}$ are fibres of seam $2=ae$, and $K_{16}$ and $K_{46}$ are fibres of seam $6=ce$. As before, this fills the holes $a$ and $c$ in all fibres. The fibre becomes an annulus between $b$, at $r=0$, and $d$, at $r=1$, and we have $S^1\times P_0\times I$. Let $f=x_5$. Then
\[
x_2=x_6=0,\qquad x_7=-f,\qquad x_4=x_0,\qquad x_1=x_3+f .
\]
The last three equations are the leg equations of the seams $0$, $4$ and $1$.

\smallskip
\emph{Over $ac|bd$.} $K_{04}$ is a circle around the filled holes $a$ and $c$ in a fibre. It is trivial with framing $0$. $K_{05}$ and $K_{07}$ are level with class $x_0+f$, with nothing between them.

\smallskip
\emph{Over $ad|bc$.} $K_{15}$, $K_{13}$ and $K_{37}$ are level, at $r=0$, in the middle, and at $r=1$. All have the class $x_3$, up to sign, and there is nothing between them.

\smallskip
So we can fill these two boundary tori, and get $V\times I$ with a solid torus $V$. Let $g=\frac12(x_2+x_5)$ be the circle around $cd$. Seam $2$ gives $x_3+x_4+g=x_2=0$. In $H_1(V)$ we have $x_3=0$ and $x_0=-f$, so $g=f$. So the meridian of $V$ is $\mu=g-f$, and its core is parallel to $f$.

\smallskip
\emph{Over $ab|cd$.} The circle around $ab$ is $g-f$, by the leg equation for the curve $cd$ before the blow-up, $x_2+x_5+(\text{circle around }ab)=g$. There are three level curves:
\[
\begin{array}{@{}l@{\quad}l@{}}
K_{25}: & \text{at $r=0$, class $g-f=\mu$;}\\
K_{E_0}: & \text{in the middle, class $g+(g-f)=2\mu+f$;}\\
K_{67}: & \text{at $r=1$, class $g-f=\mu$.}
\end{array}
\]
The curves $K_{25}$ and $K_{67}$ bound meridian disks in $V\times\{0\}$ and $V\times\{1\}$, and can be omitted. The curve $K_{E_0}$ meets a meridian disk of $V$ once. So its $2$-handle cancels the $1$-handle of $V\times I=S^1\times B^3$. Hence $B^4$ closes to $E_0'$, and $E_0'\cong S^4$.

\smallskip
\emph{The surgery.} With a suitable sign of the full twist $\beta$ we have $H(\beta)=\Sigma_{1,1}\times I$, with the marking of Section~\ref{sec:openai}. The braid $\beta$ is obtained from the trivial string link by surgery with coefficient $\pm1$ on the circle $c$ around the two strands. Times $S^1$, this is surgery of multiplicity $\pm1$ on the torus $S^1\times c\subset E_0'\cong S^4$, and it gives $E$. By \cite{E} $E$ is not diffeomorphic to $S^4$. By \cite[Lemma~G.7]{AC} every surgery on the smoothly unknotted torus that gives a homology sphere gives $S^4$. So $S^1\times c$ is smoothly knotted.\qed

\section{An example: a sequence of exotic 4-spheres}\label{sec:part2}

In the last section we developed a theory of finite type invariants of homotopy $4$-spheres, but it is not clear that this theory is non-trivial. Ultimately, we would expect a theory of weight systems and a universal invariant like the Kontsevich integral. For now, we content ourselves with one example. In this section we study the sequence of surgeries on the torus in $S^4$ constructed by Alp\"oge and Claude \cite{AC}. We show that a single rational finite type invariant that detects their exotic $4$-sphere would detect infinitely many exotic $4$-spheres. Then we turn to a candidate for such an invariant, which comes from the count of non-abelian monopoles in \cite{AC}. We show that this count defines an invariant of homotopy $4$-spheres. We conjecture that it is a partial finite type invariant, and we expect it to be closely related to the Casson invariant. We take the results of \cite{AC} as given.

The appearance of non-abelian monopoles also suggests that we are on the right track. For homotopy $4$-spheres, the Seiberg--Witten invariants are all zero, hence we are looking for some kind of secondary invariants. There is an analogy with links. Seiberg--Witten invariants are related to Alexander polynomials via surgery on tori \cite{FS}, and the Alexander polynomial is essentially made of linking numbers. When the linking numbers of a link vanish, the next invariants to look at are Milnor's $\bar\mu$-invariants. So we think of the count of non-abelian monopoles as some kind of $\bar\mu$-invariant for homotopy $4$-spheres. This is only a heuristic, and it is not used below.

We first describe the sequence and prove the theorem (Section~\ref{sec:line}). Then we show that the count of monopoles is an invariant (Section~\ref{sec:delta}), state the conjecture on its values and the consequences (Section~\ref{sec:conj}), and explain why we expect a polynomial (Section~\ref{sec:prongs}). We end with open problems (Section~\ref{sec:questions}), and with a list of what each result rests on (Section~\ref{sec:rests}).

\vspace{0pt plus 7\baselineskip}\penalty-400\vspace{0pt plus -7\baselineskip}
\subsection{The sequence and the theorem}\label{sec:line}

\subsubsection{The torus}
Our starting point is the torus $F\subset S^4$ constructed in \cite{AC}. Its construction contains a large parameter, which we fix once and for all as in \cite{AC}. The complement of $F$ has fundamental group $\pi_1(S^4\setminus F)=\Z$, generated by the meridian $z$. Let $\lambda_0$ be the null-homologous push-off of a certain curve on $F$.\footnote{In \cite{AC} this curve is called $\delta_0$, and the curve $\lambda$ below is called $\delta$. We keep the letter $\delta$ for the invariant.} Since the fundamental group is $\Z$, a null-homologous curve in the complement is null-homotopic. So $F$ is $\pi_1$-null in this direction, in the sense of Definition~\ref{def:null}, and surgery on $F$ gives a sequence
\[
\Sigma_b=\text{surgery on $F$ with new meridian }z+b\,\lambda_0,\qquad b\in\Z .
\]
By Lemma~\ref{lem:stay} all $\Sigma_b$ are homotopy $4$-spheres, see also \cite[Thm.~3.1, Rem.~3.12]{AC}. Two of them are known: $\Sigma_0=S^4$ \cite[Thm.~G.1]{AC}, and $\Sigma_1$ is the exotic sphere of \cite{AC}. Nothing is said in \cite{AC} about the smooth structure of the other $\Sigma_b$ \cite[Sec.~26.4]{AC}. This is what we study here.

\begin{remark}
Given \cite{AC}, the torus $F$ is smoothly knotted \cite[Cor.~G.2]{AC}. The reason is that every surgery on the unknotted torus that gives a homology sphere gives $S^4$, while $\Sigma_1$ is exotic. On the other hand, by \cite[Thm.~1.1]{Co} it is topologically unknotted, since its group is $\Z$. So $F$ has the same property as the torus of Theorem~\ref{thm:torus}.
\end{remark}

\subsubsection{One invariant would detect infinitely many exotic spheres}

\begin{theorem}[given \cite{AC}]\label{thm:main}
Let $f$ be an invariant of oriented homotopy $4$-spheres with rational values that is defined for all $\Sigma_b$ and is of finite type of degree $\le d$ on the sequence $\{\Sigma_b\}$, for example any rational invariant of finite type of degree $\le d$. If $f(\Sigma_1)\ne f(S^4)$, then the following statements hold.
\begin{enumerate}[label=(\alph*)]
\item $\Sigma_b$ is not diffeomorphic to $S^4$ for all $b\in\Z$ with at most $d$ exceptions, one of which is $b=0$.
\item Each $\Sigma_b$ is orientedly diffeomorphic to at most $d$ of the $\Sigma_{b'}$, itself included. So infinitely many of the $\Sigma_b$ are pairwise not diffeomorphic.
\end{enumerate}
\end{theorem}
\begin{proof}
The function $b\mapsto f(\Sigma_b)$ is killed by all differences of order $d+1$, so it is a polynomial in $b$ of degree at most $d$, as in Proposition~\ref{prop:lines}. It is not constant, since $f(\Sigma_0)=f(S^4)\ne f(\Sigma_1)$. Hence it takes every value at most $d$ times. This gives the first statement of (b). It also gives (a), because a homotopy $4$-sphere that is diffeomorphic to $S^4$ is orientedly diffeomorphic to it, as $S^4$ has an orientation reversing diffeomorphism. An unoriented diffeomorphism class contains at most two oriented ones, so it contains at most $2d$ of the $\Sigma_b$, and there are infinitely many classes.
\end{proof}

That $\Sigma_1$ is exotic is not used in the proof. It follows from the assumption, so a topological definition and computation of such an invariant $f$ would give an independent confirmation of exotic $4$-spheres. The same argument applies to every sequence of a $\pi_1$-null torus in $S^4$, for example to the sequences $X(K_0^{(q)},K_1)$, $q\in\Z$, of Theorem~\ref{thm:onetorus}.

\vspace{0pt plus 7\baselineskip}\penalty-400\vspace{0pt plus -7\baselineskip}
\subsection{The monopole invariant}\label{sec:delta}

\subsubsection{What is counted}
The exotic sphere $\Sigma_1$ is detected in \cite{AC} by a signed count of solutions of monopole equations. We describe only the shape of the equations. They are given in \cite[Sec.~4]{AC}.

The gauge group is $G=SU(2)_1\times SU(2)_2\times U(1)_0\times U(1)'$, where \cite{AC} writes $Sp(1)$ for $SU(2)$. Let $E_1,E_2,L_0,L'$ be the corresponding bundles. The unknowns are a connection and two kinds of spinors, $R$ and $x$. The spinor $R=(R_1,R_2)$ has values in $E_1\otimes\operatorname{ad}E_2\otimes L_0$. The spinor $x$ is a doublet of one of the two $SU(2)$ factors, twisted by $L'$. If it is a doublet of $SU(2)_1$, we get the system of equations $U_1$, and if it is a doublet of $SU(2)_2$, we get the system $U_2$. The finite group $\Gamma=\{(\epsilon,\epsilon_2;\epsilon,\epsilon)\}\subset G$, $\epsilon,\epsilon_2=\pm1$, acts trivially on all fields of $U_1$. For suitable metrics the solutions of $U_1$ form a compact set modulo gauge, and there is a degree, the signed number of solutions after a small perturbation.

The equations are written on a \emph{bundle datum}, that is, with transition functions over a finite atlas. We use \emph{diagonal} data, for which both $SU(2)$ bundles are identified with the spinor bundle $S^+$ and the line bundles are trivial. The \emph{levels} of a datum are the second Chern numbers of the two $SU(2)$ bundles, up to sign, and a \emph{sibling} is a datum that is isomorphic to the given one off a finite set. Siblings appear when solutions bubble.

Such a degree depends on the metric. If the metric varies in a path, solutions can disappear into configurations with $x\equiv0$. The idea of \cite{AC} is to control this by a \emph{sandwich} \cite[Def.~6.1]{AC}: a diagonal datum with a path of metrics and couplings, $s\in[0,1]$, such that
\begin{enumerate}[label=(S\arabic*)]
\item no solution of $U_1$ has $x\equiv0$ along the path;
\item $U_2$ has no solution at $s=0$;
\item $U_1$ has no solution of higher level at $s=1$.
\end{enumerate}
In (S1) and (S2) the solutions on all siblings are included whose levels are at least those of the datum. A degree of the sandwich is a degree of $U_1$ at $s=1$. If there is one, it is unique up to sign. We use the following results.

\begin{fact}[{\cite[Thm.~B, Thm.~C, Prop.~25.4]{AC}}]\label{in:AC}
Every degree of every sandwich on $S^4$ is $0$, and the constant path at the round metric is a sandwich on $S^4$ with degree $0$. On $\Sigma_1$ there is a sandwich whose degree is twice an odd number.
\end{fact}

\subsubsection{The degree does not depend on the sandwich}
In \cite{AC} the degree is attached to a sandwich, and it is not claimed to be an invariant of homotopy $4$-spheres \cite[Sec.~26.4]{AC}. We now show that it is one.

\begin{theorem}[given {\cite[Thm.~12.1, Sec.~4--5, 13]{AC}}]\label{thm:unique}
Let $X$ be an oriented homotopy $4$-sphere. If two sandwiches on $X$, both inducing the given orientation, have degrees $n$ and $n'$, then $n'=\pm n$. So
\[
\delta(X)=|\text{degree of any sandwich on }X|
\]
is an invariant of oriented diffeomorphism, defined for all $X$ that have a sandwich with a degree.
\end{theorem}

The idea is to run the first sandwich backwards, to join its beginning to the beginning of the second one by any path of metrics, and then to run the second one forwards. Along this path we use the joint system of \cite{AC}, which contains both spinors, one coupled as in $U_1$ and one as in $U_2$. Conditions (S1)--(S3) say exactly that no solutions are lost. The argument is the one that \cite{AC} uses to compare a sandwich with the round metric on $S^4$, with a second sandwich in place of the round metric. First we need two lemmas.

\begin{lemma}\label{lem:common}
Let two sandwiches on $X$, with the same orientation, be given on data $B$, $B'$ over two atlases. After both atlases are replaced by a common refinement, the second is isomorphic to a sandwich on $B$. Conditions (S1)--(S3) and the degrees do not change.
\end{lemma}
\begin{proof}
Take a common refinement by sets whose images are balls. Solutions and degrees do not change under restriction. Every sibling of the restricted datum comes from one of the old datum, because a $G$-bundle over a contractible chart is trivial.

Now let $B,B'$ be on one atlas, with transitions $p_{cd},p'_{cd}\in SU(2)_+\times SU(2)_-$. Rescaling the frames of the first sandwich by the second path of metrics $g'_s$, we get orthonormal frames for $g'_s$ with the transitions of $B$ \cite[Def.~4.2]{AC}. They differ from the frames of the second sandwich by $\rho_c(s)\in SO(4)$, since the orientations agree. Lift $\rho_c$ to $\hat\rho_c(s)\in SU(2)_+\times SU(2)_-$. Then $p'_{cd}=\pm\hat\rho_c(s)^{-1}p_{cd}\,\hat\rho_d(s)$ with a locally constant sign that does not depend on $s$ and acts trivially on all fields. As the data are diagonal, $\hat\rho_c$ also acts on the two $SU(2)$ factors of $G$, and gives an isomorphism of $(B',g'_s)$ with $(B,g'_s)$ for each $s$. It preserves solutions, siblings and levels.
\end{proof}

\begin{lemma}\label{lem:hs}
What \cite[Sec.~13]{AC} uses about $S^4$, except for the round metric, holds for every oriented homotopy $4$-sphere $X$: any two metrics on a datum are joined by a path on the same datum; closed $1$- and $2$-forms are exact; abelian levels vanish; the level of $S^+$ is $1$; at positive levels no parallel projector splits an $SU(2)$ factor; and $d^*+d^+$ has kernel $0$ and cokernel the constants, so its index is $d_0=-1$.
\end{lemma}
\begin{proof}
This follows from $\pi_1(X)=1$ and $H^2(X;\mathbb R)=0$, as in the proofs of \cite[Lemma 4.8, Cor.~26.2]{AC}. The level of $S^+$ is $\frac14(2\chi+3\sigma)=1$.
\end{proof}

\begin{proof}[Proof of Theorem~\ref{thm:unique}]
By Lemma~\ref{lem:common} we have one datum $B$. Run the first sandwich backwards on $[0,\frac13]$, join its start to the start of the second one on $[\frac13,\frac23]$ by any path of metrics and positive couplings, and run the second one forwards on $[\frac23,1]$. All couplings fit into the joint system $J$ of \cite[Def.~13.1]{AC}, with doublets $x^{(1)},x^{(2)}$, norms $n_i=\|x^{(i)}\|^2$ and constants $r_1<r_2<r_3<r_4$. We take $r_4$ smaller than $\|x\|^2$ for all solutions of $U_1$ at the two ends. This is possible, since these solutions are compact modulo gauge and have $x\not\equiv0$ by (S1). The only change is the open set
\[
D=\{\tfrac13<t<\tfrac23\}\ \cup\ \{n_1>r_3\} .
\]

\emph{Wall-free.} Let a solution on a sibling of levels at least those of $B$ have $(t,n)$ in the closure of $D$. It is fully irreducible by the proof of \cite[Lemma 13.3]{AC}. We show that $(t,n)$ is in $D$. The other points of the closure are of two kinds.
\begin{itemize}
\item $t=\frac13$ or $\frac23$, and $n_1\le r_3$. By \cite[Lemma 13.2]{AC} we get a solution of $U_2$ at the start of one of the sandwiches. (S2) excludes it.
\item $t\le\frac13$ or $t\ge\frac23$, and $n_1=r_3$. We get a solution of $U_1$ with $x\equiv0$ within one of the sandwiches. (S1) excludes it.
\end{itemize}

\emph{Ends.} At $t=0$ and $t=1$ a solution in $D$ has $n_1>r_3$, so it is a solution of $U_1$ at $s=1$ of the first or second sandwich. By (S3) its level is not higher than that of $B$.

\emph{Conclusion.} $J$ is proper \cite[Lemma 13.2]{AC}, has index $0$ since $d_0=-1$, and is orientable \cite[Prop.~4.14]{AC}. So \cite[Thm.~12.1]{AC} gives one integer $N$ that is a degree of $J$ on $D$ both at $t=0$ and at $t=1$. By \cite[Lemma 13.5]{AC}, $\pm n$ is a degree at $t=0$ and $\pm n'$ is one at $t=1$. Degrees at one time are unique up to sign \cite[Prop.~5.11(a)]{AC}. Hence $|n|=|N|=|n'|$.
\end{proof}

\subsubsection{The degree is even}
The equations have a symmetry $C$, which acts by $R_2\mapsto-R_2$ and inverts $U(1)_0$.

\begin{theorem}[given {\cite[Sec.~4--6, 13]{AC}}]\label{thm:even}
Every degree of a sandwich on a homotopy $4$-sphere $X$ is even.
\end{theorem}
\begin{proof}
The symmetry $C$ preserves the diagonal datum and the equations of $U_1$, and has sign $+1$ \cite[Prop.~4.15, 5.11(e)]{AC}. Let $\mathcal Z$ be the set of solutions at $s=1$. They are irreducible, with stabiliser $\Gamma$.

\emph{(1) Fixed classes.} Suppose $C$ fixes the gauge class of $c\in\mathcal Z$. Then $gC$ fixes $c$ for a gauge transformation $g=(g_1,g_2;g_0,g')$, and $(gC)^2=(g_1^2,g_2^2;1,g'^2)\in\Gamma$. So $g_1^2=g'^2=1$ and $g_2^2=\pm1$. After multiplication by an element of $\Gamma$ we have $g_1=1$, and after a gauge transformation $g_0=1$, since $X$ is simply connected. If $g'=-1$, then $x\equiv0$, which (S1) excludes. If $g_2^2=-1$, then $E_2$ splits, which is impossible at positive level. So up to $\Gamma$ and a gauge transformation $c$ is fixed by $C$ itself, that is, $R_2=0$ and the connection of $L_0$ is trivial.

\emph{(2) The index of the fixed part.} At such a $c$ the deformation operator splits into a $C$-invariant and an anti-invariant part. The invariant fields are $x$, $R_1$ and the forms with values in $\operatorname{ad}E_1$, $\operatorname{ad}E_2$ and the Lie algebra of $U(1)'$. With $d_0=-1$ and $d_1=-11$ \cite[Prop.~4.15, Rem.~4.16]{AC} the index of the invariant part is
\[
\underbrace{-2d_0}_{x}\ \underbrace{-d_1}_{R_1}\ +\ \underbrace{2d_1+d_0}_{\text{connections}}\ =\ d_1-d_0\ =\ -10 .
\]

\emph{(3) A free perturbation.} Choose a finite spanning family of perturbations for $\mathcal Z$ that is invariant under $C$, with parameter space $\Lambda=\Lambda^+\oplus\Lambda^-$ \cite[proof of Prop.~5.4]{AC}. The solutions of the relaxed equations modulo gauge near $\mathcal Z$ form a manifold $Y$ with $\dim Y=\dim\Lambda$ and an equivariant map $\pi:Y\to\Lambda$, proper near $0$, of degree $\pm n$. By (2) the fixed set $Y^C$ has dimension $\dim\Lambda^+-10$, and $\pi(Y^C)\subset\Lambda^+$. By Sard's theorem there is a small $v\in\Lambda^+$ outside $\pi(Y^C)$. Then $C$ acts freely near $\pi^{-1}(v)$, and a small equivariant perturbation makes $\pi-v$ transverse. We get finitely many regular zeros in pairs $\{z,Cz\}$. The two zeros of a pair have the same sign, because $C$ has sign $+1$. So $n$ is even.
\end{proof}

\begin{corollary}[given \cite{AC}]\label{cor:delta}
The invariant $\delta$ takes values in $\{0,2,4,\dots\}$. It is not constant: $\delta(S^4)=0$, and $\delta(\Sigma_1)\equiv2$ modulo $4$.
\end{corollary}
\begin{proof}
This follows from Theorems~\ref{thm:unique} and~\ref{thm:even} and Input~\ref{in:AC}.
\end{proof}

We take $\delta$ as an absolute value, because the degree is defined only up to sign. Whether the count has a natural sign is an interesting open question (Question~\ref{q:sign}).

\vspace{0pt plus 7\baselineskip}\penalty-400\vspace{0pt plus -7\baselineskip}
\subsection{The conjecture on the sequence}\label{sec:conj}

The spheres $\Sigma_b$ are oriented by the complement of $F$, which they share. Put
\[
p=|1-4b|,\qquad \tri_b=\frac{p^2-1}8=b(2b-1).
\]
The odd number $p$ is the number of \emph{prongs} of the core, explained in Section~\ref{sec:prongs}. The number $\tri_b$ is a triangular number: $\tri_b=1+2+\dots+\frac{p-1}2$. For $b=0,1,-1,2,-2,3$ it is $0,1,3,6,10,15$.

\begin{conjecture}\label{conj:poly}
The number $\delta(\Sigma_b)$ is defined for all $b\in\Z$, and the following statements hold.
\begin{enumerate}[label=(\alph*)]
\item There is a polynomial $m(t)$ with rational coefficients and degree at most $4$ such that $\delta(\Sigma_b)=2|m(b)|$ for all $b\in\Z$.
\item One can take $m(b)=\tri_b^2$, that is, $\delta(\Sigma_b)=2\tri_b^2=2b^2(2b-1)^2$.
\end{enumerate}
\end{conjecture}
In (b) the values are $0,2,18,72,200,450$ for $b=0,1,-1,2,-2,3$. This agrees with the values for $b=0$ and $b=1$ in Input~\ref{in:AC}, which are $0$ and twice an odd number.

\begin{proposition}[given \cite{AC}]\label{prop:conseq}
\leavevmode
\begin{enumerate}[label=(\alph*)]
\item If Conjecture~\ref{conj:poly}(a) holds, then on the sequence $\{\Sigma_b\}$ the invariant $\delta^2$ is nonconstant and of finite type of degree at most $8$ over $\Q$. Moreover, $\Sigma_b$ is exotic for all $b\ne0$ with at most three exceptions, and infinitely many of the $\Sigma_b$ are pairwise not diffeomorphic.
\item If Conjecture~\ref{conj:poly}(b) holds, then $\Sigma_b$ is exotic for all $b\ne0$, and no two of the $\Sigma_b$ are orientedly diffeomorphic.
\end{enumerate}
\end{proposition}
\begin{proof}
(a) We have $\delta(\Sigma_b)^2=4m(b)^2$, a polynomial in $b$ of degree at most $8$. So it is killed by all differences of order $9$. It is not constant, since $\delta(\Sigma_0)=0$ and $\delta(\Sigma_1)\ne0$. The polynomial $m$ is not zero, so it has at most four zeros, and one of them is $b=0$. If $m(b)\ne0$, then $\Sigma_b$ is not diffeomorphic to $S^4$. The last statement is Theorem~\ref{thm:main}(b) for $f=\delta^2$. (b) The number $\tri_b=\frac{p^2-1}8$ is not $0$ for $b\ne0$, and it takes different values for different $b$, since $p=|1-4b|$ does.
\end{proof}

The square is needed because $\delta$ is an absolute value.

\subsection{Why we expect a polynomial}\label{sec:prongs}

We now explain the picture behind Conjecture~\ref{conj:poly}. \emph{This section is a heuristic.} It describes what is shown in \cite{AC} for $b=1$, and what we expect for the other $b$. Only Lemma~\ref{lem:countp} is proved here. The surgery removes a neighbourhood of $F$ and glues in a new one. The torus in its middle is the \emph{core}.

\subsubsection{Solutions concentrate at the core}
Let $\lambda=\lambda_0+4z$. The new meridian is $z+b\lambda_0=(1-4b)z+b\lambda$, up to sign
\[
p\,z+j\,\lambda,\qquad p=|1-4b|,\quad j=-|b| .
\]
For $b=1$ there are metrics for which the core is a short torus, and all solutions sit near the core \cite{AC}. We expect the same for all $b\ne0$.

Near the core the problem is two-dimensional. Let $u$ be the complex coordinate normal to the core. The geometry is that of $H^2\times H^2$ in a coordinate $\zeta$ with $\zeta^2=u^p$, which is defined only up to sign. So a small circle around the core looks like $p$ half turns of $\zeta$. We say that the core has $p$ prongs. In the coordinate $\zeta$ the solutions live on a cone of angle
\[
\kappa\pi,\qquad \kappa=\frac2p .
\]
For $\kappa=1$ there is no singularity, and the space is $H^2\times H^2$. There the equations have exactly one solution, and it is explicit \cite[Prop.~23.10]{AC}.

\subsubsection{Types}
A solution near the core has a holonomy around the tip of the cone. It is given by a point
\[
y=(y_1,y_2;y_0,y')
\]
in the Lie algebra of the maximal torus of $G$. Since the solution comes from the closed manifold, $y$ can take only discrete values. We call them \emph{types}. The equations have a symmetry $C$, which accounts for a factor $2$ in the count. Up to this symmetry the types are
\begin{equation}\label{eq:types}
\begin{gathered}
y_1=\tfrac12-\tfrac{m_1}p,\quad y_2=\tfrac12-\tfrac{m_2}p,\quad y_0=\tfrac{n_0}p,\quad y'=\tfrac{n'}p,\\
0\le m_1\le p,\quad 1\le m_2\le p,\quad m_2\text{ odd},\quad n_0\equiv n'\equiv m_1+1\ \text{modulo }2 .
\end{gathered}
\end{equation}
The numbers $y_0,y'$ are called fluxes. \emph{So the surgery coefficient enters only as the mesh $\frac1p$ of a lattice.} If every type occurs on $\Sigma_b$, and if the signs of solutions of different types can be compared, we get a formula
\begin{equation}\label{eq:sum}
\delta(\Sigma_b)=2|m_b|,\qquad m_b=\sum_y d\bigl(\tfrac2p,y\bigr)\qquad(b\ne0),
\end{equation}
where $d(\kappa,y)\in\Z$ is the signed number of solutions on the cone with parameter $\kappa$ and holonomy $y$.

\subsubsection{Chambers}
On the cone, $\kappa$ and $y$ are \emph{continuous} parameters. So we can forget that $\kappa=\frac2p$ and that $y$ is a type, and ask how $d(\kappa,y)$ changes. It should not change as long as the eight numbers
\[
\tfrac12-(y_1\pm y_0),\quad \tfrac12-(y_1\pm y'),\quad \tfrac12+y_1-2y_2\mp y_0,\quad \tfrac12+y_1+2y_2\mp y_0
\]
stay at distance at least $\frac\kappa2$ from the even integers. These are the exponents of the linearised equations at the tip, and the condition says that no exponent enters the critical range. If $N$ is one of the eight numbers, the condition reads
\[
2k+\tfrac\kappa2\le N\le2k+2-\tfrac\kappa2
\]
for some integer $k$. It is linear in $(\kappa,y)$. So the allowed region is a union of convex polytopes, the \emph{chambers}. On the $j$-th chamber $d$ would be a constant $c_j$. Two types in one chamber would have the same $d$, even if they belong to different $p$. Hence we expect
\begin{equation}\label{eq:chambers}
m_b=\sum_jc_j\,L_j(b),
\end{equation}
where $L_j(b)$ is the number of types with $p=|1-4b|$ in the $j$-th chamber, and the constants $c_j$ \emph{do not depend on $b$}. This is the main point. The gauge theory is in the numbers $c_j$, and the dependence on the surgery is in the numbers $L_j(b)$, which count lattice points in polytopes with four parameters. Such numbers are typically given by polynomials of degree at most $4$. This is the reason for Conjecture~\ref{conj:poly}(a).

\subsubsection{The seed chamber}
The chamber that contains $y=0$ at $\kappa=1$ is called the \emph{seed chamber}. It is given by
\[
|y_0|,|y'|\le a-y_1,\qquad 2|y_2|+|y_0|\le a+y_1,\qquad a=\tfrac{1-\kappa}2 .
\]
At its point $\kappa=1$, $y=0$ we have the smooth space $H^2\times H^2$ and exactly one solution. So $c=\pm1$ for this chamber, and we choose the signs so that $c=1$. If another chamber reaches $\kappa=1$, its constant should be $0$, since on $H^2\times H^2$ there are no solutions with $y\ne0$. For the chambers that do not reach $\kappa=1$ we do not know the constants. The simplest possibility is that they are all $0$. Then only the seed chamber contributes, and the following lemma gives Conjecture~\ref{conj:poly}(b).

\begin{lemma}\label{lem:countp}
For all $b\ne0$ the seed chamber contains exactly $\tri_b^2$ of the types (\ref{eq:types}). Exactly $\tri_b$ of them have no flux, that is, $n_0=n'=0$.
\end{lemma}
\begin{proof}
Let $p=2s+1$, so $\tri_b=\frac{s(s+1)}2$. Put $m=m_1$ and $t=p-m_1-|p-2m_2|$. Since $a=\frac12-\frac1p$, the type lies in the seed chamber if and only if
\[
|n_0|,|n'|\le m-1,\qquad |n_0|\le t-1 .
\]
In particular $m,t\ge1$. If $m_2$ runs through the odd numbers from $1$ to $p-2$, then $|p-2m_2|$ takes each of the values $1,3,\dots,p-2$ exactly once, and for $m_2=p$ we have $t\le0$. So for given $m$ the number $t$ takes each value with $1\le t\le2s-m$ and $t\equiv m$ modulo $2$ exactly once. Given $m$ and $t$, there are $m$ choices for $n'$ and $\min(m,t)$ choices for $n_0$, since $n_0\equiv n'\equiv m+1\equiv t+1$ modulo $2$.

For the pairs with $m+t=2k$, where $k=1,\dots,s$, we get by symmetry
\[
\sum_{m+t=2k}m\min(m,t)=\frac12\sum_{m+t=2k}(m+t)\min(m,t)=k\sum_{m+t=2k}\min(m,t)=k\cdot k^2 .
\]
The sum over $k$ is $1^3+2^3+\dots+s^3=\bigl(\frac{s(s+1)}2\bigr)^2=\tri_b^2$. A type without flux exists for given $(m,t)$ if and only if $m$ and $t$ are odd. There are $k$ such pairs with $m+t=2k$, and the sum over $k$ is $\tri_b$.
\end{proof}

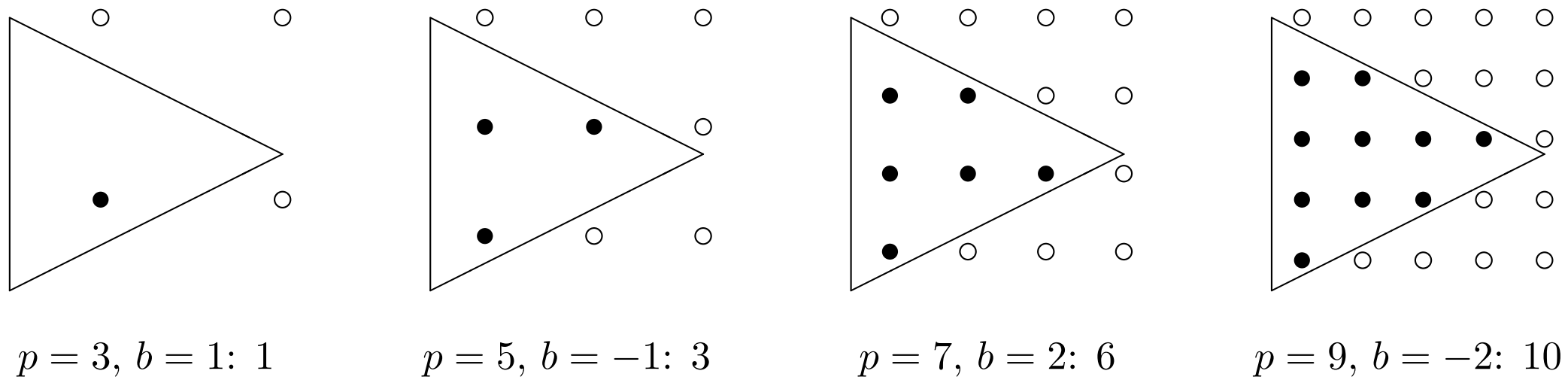
\begin{figure}[ht]
\centering
\setlength{\unitlength}{1mm}
\begin{picture}(138,36)(0,-9)
\put(0,0){\begin{picture}(24,30)
\put(0,0){\line(0,1){24}}\put(0,0){\line(2,1){24}}\put(0,24){\line(2,-1){24}}
\put(8.000,8.000){\circle*{1.3}}
\put(8.000,24.000){\circle{1.3}}
\put(24.000,8.000){\circle{1.3}}
\put(24.000,24.000){\circle{1.3}}
\put(12,-6){\makebox(0,0){\footnotesize $p=3$, $b=1$: $1$}}
\end{picture}}
\put(37,0){\begin{picture}(24,30)
\put(0,0){\line(0,1){24}}\put(0,0){\line(2,1){24}}\put(0,24){\line(2,-1){24}}
\put(4.800,4.800){\circle*{1.3}}
\put(4.800,14.400){\circle*{1.3}}
\put(4.800,24.000){\circle{1.3}}
\put(14.400,4.800){\circle{1.3}}
\put(14.400,14.400){\circle*{1.3}}
\put(14.400,24.000){\circle{1.3}}
\put(24.000,4.800){\circle{1.3}}
\put(24.000,14.400){\circle{1.3}}
\put(24.000,24.000){\circle{1.3}}
\put(12,-6){\makebox(0,0){\footnotesize $p=5$, $b=-1$: $3$}}
\end{picture}}
\put(74,0){\begin{picture}(24,30)
\put(0,0){\line(0,1){24}}\put(0,0){\line(2,1){24}}\put(0,24){\line(2,-1){24}}
\put(3.429,3.429){\circle*{1.3}}
\put(3.429,10.286){\circle*{1.3}}
\put(3.429,17.143){\circle*{1.3}}
\put(3.429,24.000){\circle{1.3}}
\put(10.286,3.429){\circle{1.3}}
\put(10.286,10.286){\circle*{1.3}}
\put(10.286,17.143){\circle*{1.3}}
\put(10.286,24.000){\circle{1.3}}
\put(17.143,3.429){\circle{1.3}}
\put(17.143,10.286){\circle*{1.3}}
\put(17.143,17.143){\circle{1.3}}
\put(17.143,24.000){\circle{1.3}}
\put(24.000,3.429){\circle{1.3}}
\put(24.000,10.286){\circle{1.3}}
\put(24.000,17.143){\circle{1.3}}
\put(24.000,24.000){\circle{1.3}}
\put(12,-6){\makebox(0,0){\footnotesize $p=7$, $b=2$: $6$}}
\end{picture}}
\put(111,0){\begin{picture}(24,30)
\put(0,0){\line(0,1){24}}\put(0,0){\line(2,1){24}}\put(0,24){\line(2,-1){24}}
\put(2.667,2.667){\circle*{1.3}}
\put(2.667,8.000){\circle*{1.3}}
\put(2.667,13.333){\circle*{1.3}}
\put(2.667,18.667){\circle*{1.3}}
\put(2.667,24.000){\circle{1.3}}
\put(8.000,2.667){\circle{1.3}}
\put(8.000,8.000){\circle*{1.3}}
\put(8.000,13.333){\circle*{1.3}}
\put(8.000,18.667){\circle*{1.3}}
\put(8.000,24.000){\circle{1.3}}
\put(13.333,2.667){\circle{1.3}}
\put(13.333,8.000){\circle*{1.3}}
\put(13.333,13.333){\circle*{1.3}}
\put(13.333,18.667){\circle{1.3}}
\put(13.333,24.000){\circle{1.3}}
\put(18.667,2.667){\circle{1.3}}
\put(18.667,8.000){\circle{1.3}}
\put(18.667,13.333){\circle*{1.3}}
\put(18.667,18.667){\circle{1.3}}
\put(18.667,24.000){\circle{1.3}}
\put(24.000,2.667){\circle{1.3}}
\put(24.000,8.000){\circle{1.3}}
\put(24.000,13.333){\circle{1.3}}
\put(24.000,18.667){\circle{1.3}}
\put(24.000,24.000){\circle{1.3}}
\put(12,-6){\makebox(0,0){\footnotesize $p=9$, $b=-2$: $10$}}
\end{picture}}
\end{picture}
\caption{Types without flux, $m_1$ and $m_2$ odd, in the coordinates $(\frac{m_1}p,\frac{m_2}p)$. The full dots lie in the triangle $\frac{m_1}2<m_2<p-\frac{m_1}2$ and belong to the seed chamber. The circles do not. The triangle is fixed, and only the mesh of the lattice depends on $b$. The number of full dots is $\tri_b=1,3,6,10$.}\label{fig:types}
\end{figure}

Figure~\ref{fig:types} shows the types without flux in the seed chamber. In the coordinates $(\frac{m_1}p,\frac{m_2}p)$ they lie in a fixed triangle, and the lattice becomes finer as $p$ grows.

\subsection{Open problems and future directions}\label{sec:questions}

Our theory of finite type invariants of homotopy four spheres and the announced examples of exotic four spheres raise the hope that a structure theory of smooth four manifolds might not be impossible. The most conceptual question is the existence of some generalization of the Kontsevich integral. Technically, we would like to have a construction from Vassiliev invariants of string links to finite type invariants of homotopy four spheres, and an expansion of skein lasagna modules into finite type invariants. Any real progress here could lead to an independent proof of the existence of exotic four spheres.

Some concrete questions about our theory are as follows.

\subsubsection*{The example}
\begin{question}\label{q:const}
Is Conjecture~\ref{conj:poly} true? For part (b) one has to show that the chambers that do not reach $\kappa=1$ do not contribute.
\end{question}
\begin{question}\label{q:sign}
Does the degree of a sandwich have a natural sign, and is $\delta(-\Sigma)=\delta(\Sigma)$?
\end{question}

\subsubsection*{The theory}
\begin{question}\label{q:all}
Is $\delta^2$ of finite type for all $\pi_1$-null links? For a link of $n$ tori one expects lattice points in polytopes with $4n$ parameters, hence for $\delta^2$ a polynomial of degree at most $8$ in each multiplicity. This would bound the degree on each link, but not for all links together.
\end{question}
\begin{question}\label{q:zero}
Can every homotopy $4$-sphere be reached from $S^4$ by surgeries on $\pi_1$-null tori? Are the spaces of finite type invariants of a given degree finite dimensional?
\end{question}

\subsubsection*{String links}
\begin{question}
Is the constant $\gamma$ in Corollary~\ref{cor:first}(a) zero for all invariants of degree $2$? Let $\beta^i$ be the pure braid with $i$ full twists. The answer is yes if one sphere $X(\beta^i,\beta^j)$ with $ij\ne0$ is standard, provided that $ij\neq0$ in the field. This is a problem of handle calculus.
\end{question}
There is a second candidate for a finite type invariant, the monopole degree $\nu$ of \cite{D,E} for the group $SU(2)^4$, taken modulo $3$. Its behaviour along one torus leads to a gluing problem along $T^3$. That problem is open, and we do not discuss it here. We also do not know how the theory is related to the invariants from skein lasagna modules that are used in \cite{X}.

\pagebreak
\subsection{What the results rest on}\label{sec:rests}

\begin{center}\small
\renewcommand{\arraystretch}{1.2}
\begin{tabular}{@{}p{0.42\textwidth}p{0.52\textwidth}@{}}
\toprule
Result & Rests on\\ \midrule
Section~\ref{sec:theory}, the theory & nothing beyond standard topology\\
Theorem~\ref{thm:cross}, crossing changes & the group computation of \cite{X} (Input~\ref{in:X})\\
Theorem~\ref{in:collapse}, trivial string links & the gluing data of \cite{X}, Input~\ref{in:X}, and Section~\ref{sec:trivial}\\
Theorem~\ref{thm:product}, product form & the same as the last two\\
Theorem~\ref{thm:torus}, exotic torus & Inputs~\ref{in:X}, \ref{in:exotic}, Theorem~\ref{in:collapse} and \cite{Co,Fi,Pa}\\
Theorem~\ref{thm:onetorus}, one torus & Input~\ref{in:X}, Theorem~\ref{in:collapse}, \cite{Co}, and \cite[Lemma~G.7]{AC}\\
Theorem~\ref{in:E}, the sphere of \cite{E} & \cite{E}, Section~\ref{sec:trivial}, and \cite[Lemma~G.7]{AC}\\
Theorem~\ref{thm:main}, one invariant & \cite{AC} for the torus $F$ and $\Sigma_0=S^4$\\
Theorems~\ref{thm:unique} and~\ref{thm:even}, the invariant $\delta$ & \cite[Sec.~4--13]{AC}\\
Corollary~\ref{cor:delta}, two values of $\delta$ & the last two and Input~\ref{in:AC}\\
Proposition~\ref{prop:conseq}, consequences & Input~\ref{in:AC}, Theorem~\ref{thm:unique} and Conjecture~\ref{conj:poly}\\
Lemma~\ref{lem:countp}, the seed chamber & nothing, it is a count\\
\bottomrule
\end{tabular}
\end{center}

If \cite{X} fails, Section~\ref{sec:theory} and Section~\ref{sec:part2} are not affected, except for the last remark in Section~\ref{sec:line}. If \cite{AC} fails, Section~\ref{sec:part1} is not affected, since we use there only \cite[Lemma~G.7]{AC}, whose short proof does not depend on the rest of \cite{AC}.

\section*{Acknowledgments}
This project was directed by the author with extensive assistance from Anthropic's Claude, which helped develop the proofs of Theorems~\ref{in:collapse}, \ref{thm:torus}, \ref{thm:onetorus}, \ref{in:E}, \ref{thm:main}, \ref{thm:unique}, and~\ref{thm:even}, Lemma~\ref{lem:countp}, and the framework behind the conjecture in Section~\ref{sec:part2}. Claude also assisted with drafting the manuscript and was indispensable in constructing the examples. The author has independently verified all proofs and takes full responsibility for the content of this paper. (Note that the write-up \cite{AC} was also produced in part using an earlier version of Claude.)

\bibliographystyle{alpha}
\bibliography{biblio.bib}

@misc{AC,
  author       = {Alp{\"o}ge, L. and {Claude}},
  title        = {An exotic $4$-sphere},
  howpublished = {Write-up and {L}ean code, posted by a group of topologists, \url{https://github.com/manolesc/ExoticFourSphere}},
  month        = dec,
  year         = {2026}
}

@misc{Co,
  author = {Conway, A.},
  title  = {Unknotting orientable surfaces},
  note   = {arXiv:2609.06544},
  year   = {2026}
}

@misc{D,
  author       = {{OpenAI}},
  title        = {Polynomial monopole degrees and infinitely many exotic four-spheres},
  howpublished = {Manuscript, \url{https://github.com/openai/math}, December 4},
  year         = {2026}
}

@misc{E,
  author       = {{OpenAI}},
  title        = {The exact {Y}amabe invariant of an exotic four-sphere},
  howpublished = {Manuscript, \url{https://github.com/openai/math}, December 4},
  year         = {2026}
}

@book{FQ,
  author    = {Freedman, M. H. and Quinn, F.},
  title     = {Topology of $4$-manifolds},
  series    = {Princeton Mathematical Series},
  volume    = {39},
  publisher = {Princeton University Press},
  address   = {Princeton, NJ},
  year      = {1990}
}

@article{FS,
  author  = {Fintushel, R. and Stern, R. J.},
  title   = {Knots, links, and {$4$}-manifolds},
  journal = {Invent. Math.},
  volume  = {134},
  year    = {1998},
  pages   = {363--400},
  note    = {arXiv:dg-ga/9612014}
}

@article{HL,
  author  = {Habegger, N. and Lin, X.-S.},
  title   = {The classification of links up to link-homotopy},
  journal = {J. Amer. Math. Soc.},
  volume  = {3},
  year    = {1990},
  pages   = {389--419}
}

@article{KS,
  author  = {Kricker, A. and Spence, B.},
  title   = {{O}htsuki's invariants are of finite type},
  journal = {J. Knot Theory Ramifications},
  volume  = {6},
  year    = {1997},
  pages   = {583--597},
  note    = {arXiv:q-alg/9608007}
}

@article{Li,
  author  = {Lin, X.-S.},
  title   = {Finite type invariants of integral homology {$3$}-spheres: a survey},
  journal = {Banach Center Publ.},
  volume  = {42},
  year    = {1998},
  pages   = {205--220},
  note    = {arXiv:q-alg/9510003}
}

@article{LW1,
  author  = {Lin, X.-S. and Wang, Z.},
  title   = {On {O}htsuki's invariants of integral homology {$3$}-spheres},
  journal = {Acta Math. Sinica (English Ser.)},
  volume  = {15},
  year    = {1999},
  pages   = {293--316},
  note    = {arXiv:q-alg/9509009}
}

@article{LW2,
  author  = {Lin, X.-S. and Wang, Z.},
  title   = {Fermat limit and congruence of {O}htsuki invariants},
  journal = {Geom. Topol. Monogr.},
  volume  = {2},
  year    = {1999},
  pages   = {321--333},
  note    = {arXiv:math/9810147}
}

@article{O,
  author  = {Ohtsuki, T.},
  title   = {Finite type invariants of integral homology {$3$}-spheres},
  journal = {J. Knot Theory Ramifications},
  volume  = {5},
  year    = {1996},
  pages   = {101--115}
}

@incollection{Rob,
  author    = {Roberts, J.},
  title     = {Refined state-sum invariants of {$3$}- and {$4$}-manifolds},
  booktitle = {Geometric Topology (Athens, GA, 1993)},
  series    = {AMS/IP Stud. Adv. Math.},
  volume    = {2.1},
  publisher = {Amer. Math. Soc.},
  address   = {Providence, RI},
  year      = {1997},
  pages     = {217--234}
}

@article{Roz,
  author  = {Rozansky, L.},
  title   = {The trivial connection contribution to {W}itten's invariant and finite type invariants of rational homology spheres},
  journal = {Comm. Math. Phys.},
  volume  = {183},
  year    = {1997},
  pages   = {23--54},
  note    = {arXiv:q-alg/9503011}
}

@misc{RW,
  author = {Ren, Q. and Willis, M.},
  title  = {{K}hovanov homology and exotic $4$-manifolds},
  note   = {To appear in Ann. of Math., arXiv:2402.10452},
  year   = {2024}
}

@book{W,
  author    = {Wall, C. T. C.},
  title     = {Surgery on compact manifolds},
  edition   = {Second},
  series    = {Mathematical Surveys and Monographs},
  volume    = {69},
  publisher = {Amer. Math. Soc.},
  address   = {Providence, RI},
  year      = {1999},
  note      = {Edited by A. A. Ranicki}
}

@misc{X,
  author       = {{OpenAI}},
  title        = {Exotic four-spheres detected by {K}hovanov homology},
  howpublished = {Manuscript, \url{https://github.com/openai/math}, December 4},
  year         = {2026}
}

@article{Gl,
  author  = {Gluck, H.},
  title   = {The embedding of two-spheres in the four-sphere},
  journal = {Trans. Amer. Math. Soc.},
  volume  = {104},
  year    = {1962},
  pages   = {308--333}
}

@article{Lau,
  author  = {Laudenbach, F.},
  title   = {Sur les 2-sph{\`e}res d'une vari{\'e}t{\'e} de dimension 3},
  journal = {Ann. of Math. (2)},
  volume  = {97},
  year    = {1973},
  pages   = {57--81}
}

@article{LP,
  author  = {Laudenbach, F. and Po{\'e}naru, V.},
  title   = {A note on {$4$}-dimensional handlebodies},
  journal = {Bull. Soc. Math. France},
  volume  = {100},
  year    = {1972},
  pages   = {337--344}
}

@article{Fi,
  author  = {Fintushel, R.},
  title   = {Locally smooth circle actions on homotopy {$4$}-spheres},
  journal = {Duke Math. J.},
  volume  = {43},
  year    = {1976},
  pages   = {63--70}
}

@article{Pa,
  author  = {Pao, P. S.},
  title   = {Nonlinear circle actions on the {$4$}-sphere and twisting spun knots},
  journal = {Topology},
  volume  = {17},
  year    = {1978},
  pages   = {291--296}
}
\end{document}